\documentclass[11pt,reqno,a4paper]{amsart}
\pdfoutput=1

\usepackage{latexsym,amsthm,amssymb,amsmath,amscd,mathtools,hyperref,xpatch} 
\mathtoolsset{showonlyrefs}
\usepackage{tikz-cd}
\tikzcdset{
  cells={font=\everymath\expandafter{\the\everymath\displaystyle}},
}
\usetikzlibrary{arrows.meta,positioning,automata,calc}
\usetikzlibrary{matrix,arrows,decorations.pathmorphing}
\usepackage{bm}
\usepackage{fancyhdr}
\usepackage{mathtools}
\usepackage{mathrsfs} 
\usepackage{tcolorbox}
\usepackage{bbm}

\usepackage[normalem]{ulem}

\usepackage[all]{xy}

\usepackage[top=25truemm, bottom=20truemm,right=20truemm,left=20truemm]{geometry}

\usepackage{graphicx}

\usepackage[shortlabels]{enumitem}
\setlist[enumerate]{nosep}

\usepackage{xcolor}
\newcommand\redsout{\bgroup\markoverwith{\textcolor{red}{\rule[0.5ex]{2pt}{0.8pt}}}\ULon}

\newtheorem{theorem}{Theorem}[section]

\newtheorem*{conjecture*}{Conjecture}
\newtheorem*{theorem*}{Theorem}
\newtheorem{lemma}[theorem]{Lemma}
\newtheorem*{lemma*}{Lemma}
\newtheorem{corollary}[theorem]{Corollary}
\newtheorem*{corollary*}{Corollary}
\newtheorem{proposition}[theorem]{Proposition}
\newtheorem{remark}[theorem]{Remark}
\newtheorem{definition}[theorem]{Definition}
\newtheorem*{definition*}{Definition}
\newtheorem*{definitions*}{Definitions}

\newtheorem*{question*}{Question}

\newtheorem*{questions*}{Questions}

\newtheorem{thm}{Theorem}[section]

\newcommand{\cA}{\mathcal A}
\newcommand{\cB}{\mathcal B}
\newcommand{\cC}{\mathcal C}
\newcommand{\cD}{\mathcal D}
\newcommand{\cE}{\mathcal E}
\newcommand{\cF}{\mathcal F}
\newcommand{\cG}{\mathcal G}
\newcommand{\cH}{\mathcal H}

\newcommand{\cK}{\mathcal K}
\newcommand{\cL}{\mathcal L}

\newcommand{\cO}{\mathcal O}

\newcommand{\cQ}{\mathcal Q}
\newcommand{\cR}{\mathcal R}
\newcommand{\cS}{\mathcal S}

\newcommand{\cU}{\mathcal U}
\newcommand{\cV}{\mathcal V}

\newcommand{\cX}{\mathcal X}

\def\Nz{\mathbb{N}}

\def\Qz{\mathbb{Q}}

\def\Zz{\mathbb{Z}}

\def\1z{\mathbb{1}}
\newcommand{\fS}{\mathfrak S}

\def\SEMI{\mbox{$\times\kern-2pt\vrule height5pt width.6pt \kern3pt $}}

\newcommand{\End}{{\rm End}\,}
\newcommand{\Aut}{{\rm Aut}\,}

\newcommand{\id}{{\rm id}}

\newcommand{\Iso}{{\rm Iso}} 

\newcommand{\mfr}{\mathfrak{r}}
\newcommand{\mfs}{\mathfrak{s}}
\newcommand{\mff}{\mathfrak{f}}
\renewcommand{\r}{\mathfrak{r}}
\newcommand{\s}{\mathfrak{s}}

\newcommand{\Gal}{\textup{Gal}}

\newcommand{\sign}{\textup{sign}}

\newcommand{\acts}{\curvearrowright} 

\newcommand{\pr}{\textup{pr}}

\newcommand{\ol}{\overline}

\newcommand{\Ker}{\textup{Ker}}

\newcommand{\Ad}{\textup{Ad}}

\DeclareMathOperator{\rank}{rank}

\newcommand{\A}{\bm{A}}

\newcommand{\F}{\bm{F}}

\renewcommand{\H}{\textup{H}}
\newcommand{\E}{\textup{E}}

\newcommand{\Homeo}{\textup{Homeo}}
\renewcommand{\Aut}{\textup{Aut}}
\newcommand{\Out}{\textup{Out}}
\newcommand{\Inn}{\textup{Inn}}

\newcommand{\GL}{\textup{GL}}
\newcommand{\Sym}{\textup{Sym}}

\DeclareMathOperator{\supp}{supp}
\newcommand{\Bij}{\textup{Bij}}
\newcommand{\sA}{\mathscr{A}}
\newcommand{\sS}{\mathscr{S}}

\newcommand{\sfM}{\mathsf{M}}
\newcommand{\sfC}{\mathsf{C}}

\begin{document}

\title{Every countable group is the outer automorphism group of a topological full group}

\thispagestyle{fancy}

\author{Chris Bruce}\thanks{C. Bruce is supported by the Engineering and Physical Sciences Research Council [grant number UKRI3684]}
\address[Chris Bruce]{School of Mathematics, Statistics and Physics, Herschel Building, Newcastle University, Newcastle upon Tyne, NE1 7RU, United Kingdom}
\email[Bruce]{chris.bruce@newcastle.ac.uk}

\author{Takuya Takeishi}\thanks{T. Takeishi is supported by JSPS KAKENHI Grant Number 24K06780}
\address[Takuya Takeishi]{Faculty of Arts and Sciences, Kyoto Institute of Technology, Matsugasaki, Sakyo-ku, Kyoto, Japan}
\email[Takeishi]{takeishi@kit.ac.jp}

\date{\today}

\begin{abstract}
We prove that every countable group is the outer automorphism group of a topological full group of a second-countable, Hausdorff, purely infinite, expansive, minimal, effective groupoid with Cantor unit space. Such topological full groups are simple, finitely generated, and have selfless reduced group C*-algebras by general theory. Our construction produces topological full groups that are acyclic and contain all Brin--Thompson groups, so they are neither hyperlinear, sofic, nor MF.
We also give an alternative canonical realisation theorem for finite groups using the groupoids associated with algebraic number fields.
\end{abstract}

\maketitle

\section{Introduction}
\emph{Topological full groups} of Cantor minimal systems were introduced by Giordano, Putnam, and Skau, who showed that they are complete invariants for flip conjugacy \cite{GPS99}. They have since led to several breakthroughs in group theory. Matui proved that the commutator subgroup of such a group is simple, and finitely generated precisely when the underlying system is conjugate to a minimal subshift \cite{Mat06}. Juschenko and Monod then showed that these groups are amenable; together with Matui's results, this gave the first infinite, finitely generated, simple, amenable groups \cite{JM13}. Matte Bon later used minimal subshifts of slow complexity to obtain the first such groups with the Liouville property \cite{MBon14}. Matui generalised the construction to \'{e}tale groupoids $\cG$ with Cantor unit space: the topological full group $\F(\cG)$ consists of the homeomorphisms of $\cG^{(0)}$ that locally agree with the action of $\cG$ \cite{Mat12}. For instance, the Higman--Thompson groups $V_{n,1}$, including Thompson's group $V$, are the topological full groups of the groupoids of full one-sided shifts, and those of Cuntz--Krieger groupoids generalise them \cite{Mat15, Nek04}. Nekrashevych's construction of the first simple groups of intermediate growth also relies on topological full groups \cite{Nek18}, and Skipper, Witzel, and Zaremsky used the R\"{o}ver--Nekrashevych groups \cite{Nek04,Rov99}, which are topological full groups of groupoids arising from self-similar group actions \cite{Nek09}, to construct, for every $n\geq 2$, the first simple groups of type $F_n$ but not of type $F_{n+1}$ \cite{SWZ19}. Finally, Matui extended the rigidity results of Giordano, Putnam, and Skau to groupoids: if $\cG_1$ and $\cG_2$ are minimal, effective, \'{e}tale groupoids with Cantor unit space, then every isomorphism $\F(\cG_1)\to\F(\cG_2)$ is induced by an isomorphism $\cG_1\to\cG_2$ \cite[Section~3]{Mat15}. In particular, every automorphism of $\F(\cG)$ comes from an automorphism of $\cG$.

In recent work with Xin Li \cite{BLT}, we proved that the outer automorphism groups of the topological full groups of Cuntz--Krieger groupoids are C*-simple. In this work, the identification of outer automorphism groups of topological full groups with the outer automoorphism groups of groupoids was crucial, which motivated us to investigate automorphism groups of groupoids in general. As a first step, we used the groupoid rigidity theorem from \cite[Corollary~5.9]{BruceLiII} to prove that, for every algebraic number field $K$, the group $\Gal(K/\Qz)$ appears naturally as the outer automorphism group of the topological full group of the $ax+b$-groupoid attached to $K$ (see Theorem~\ref{thm:B} below).
These number-theoretic examples suggested a more general realisation problem: whether every countable group can arise as the outer automorphism group of the topological full group of a minimal effective groupoid over the Cantor set. Combining the more general groupoid rigidity results of \cite{BruceLiII} with the cocycle superrigidity results of \cite{CJ17,Cohen20,Jiang23}, we arrived at the following realisation theorem:
\begin{thm}\label{thm:A}
  For any countable group $\Gamma$, there exists a second-countable, Hausdorff, purely infinite, expansive, minimal, effective groupoid $\cG$ with Cantor unit space whose topological full group $\F(\cG)$ satisfies $\Out(\F(\cG))\cong\Gamma$.  
\end{thm}
Minimality and effectiveness are basic regularity conditions: minimality rules out constructions such as disjoint unions of unrelated dynamical systems, and effectiveness rules out redundant local symmetries that act trivially on the unit space.

For the groupoid $\cG$ constructed in our proof, $\F(\cG)$ is simple and finitely generated (Corollary~\ref{cor:simple-fg}). Indeed, minimality and expansiveness imply that Nekrashevych's alternating group $\A(\cG)$ is simple and finitely generated \cite{Nek19}, and a homology calculation together with \cite{Li25} shows that $\F(\cG)=\A(\cG)$. Moreover, minimality and pure infiniteness imply that the reduced group C*-algebra of $\F(\cG)$ is simple \cite{BS19,LBMB18}, and even selfless by recent work \cite{Arimoto}; these are extreme forms of nonamenability of $\F(\cG)$.

Our construction has further surprising features: the same homology calculation shows that $\F(\cG)$ is acyclic \cite{Li25}, and $\F(\cG)$ contains the Brin--Thompson group $nV$ for every $n\geq 1$, so it is neither hyperlinear, sofic, nor MF by recent work of Fournier-Facio, Sauer, and Schesler \cite{F-FSS26}.

For finite groups, we also give an alternative realisation by natural number-theoretic examples. Let $\cH_K$ be the $ax+b$-groupoid attached to an algebraic number field $K$ (see Section~\ref{sec:ax+b}).
\begin{thm}\label{thm:B}
For every number field $K$, there is a canonical isomorphism $\Gal(K/\Qz)\cong\Out(\F(\cH_K))$.
\end{thm}
Here, $\Gal(K/\Qz)$ denotes the group of field automorphisms of $K$, even when $K/\Qz$ is not Galois. By a theorem of Fried \cite{Fried}, every finite group arises in this way. The groupoids appearing in Theorem~\ref{thm:B} are very different from those from Theorem~\ref{thm:A}. For instance, $\cH_K$ is not expansive.

\subsection*{Outline of the construction}
We give an overview of the construction of the groupoid appearing in Theorem~\ref{thm:A}.
Let $\Gamma$ be a countable group. By \cite[Proposition~3.7]{BLT} (see Proposition~\ref{prop:outer-groups}), it suffices to construct a groupoid $\cG$ with the properties listed in Theorem~\ref{thm:A} such that $\Out(\cG)\cong\Gamma$, where $\Out(\cG)$ is the outer automorphism group of $\cG$ in the sense of \cite{BLT} (see Definition~\ref{def:outer-groups}).

The idea is to encode $\Gamma$ in the symmetries of an index set. By a classical theorem of Obraztsov \cite{Ob96}, there is an infinite, finitely generated, simple group $H$ with $\Out(H)\cong\Gamma$, and $H$ will serve as our index set. Our building block is the groupoid $\cK$ of the algebraic action $\{\pm 1\}\times 2^\Nz\acts\Zz$ from \cite{BruceLiI}. Its unit space is the $2$-adic integers $\Zz_2$ and it is generated by the maps $x\mapsto x+1$, $x\mapsto 2x$, and $x\mapsto -x$, so its topological full group $\F=\F(\cK)$ is a Thompson-like group containing Thompson's group $V$ (Lemma~\ref{lem:G2-sub}, via \cite{BKT}). The groupoid $\cK$ is expansive, and combining the homology computation $\H_0(\cK)=0$, $\H_1(\cK)\cong\Zz/2\Zz$ of \cite{BKT} with the AH exact sequence \cite{Li25} and Nekrashevych's results \cite{Nek19} shows that $\F$ is finitely generated (Proposition~\ref{prop:F-fg}). Moreover, $\cK$ is rigid: by the rigidity results of \cite{BruceLiII}, $\Out(\cK)$ is trivial (Proposition~\ref{prop:outer}). We then form the \emph{restricted product} $\cE_H$ of copies of $\cK$ indexed by $H$ with unit space $X=\Zz_2^H$ (Definition~\ref{def:EH}). The group $\Bij(H)$ of all bijections of $H$ acts canonically on $\cE_H$. Moveover, although all automorphisms of $\cK$ are inner, the diagonal action of $\Aut(\cK)$ on $\cE_H$ acts by non-inner automorphisms, so we need to modify the construction to exclude bijections that do not come from $\Aut(H)$ and the diagonal action of $\Aut(\cK)$.

To cut these permutations down to $\Out(H)$, we let $D_H\coloneqq (H\times H)\rtimes\Zz/2\Zz$ act on $H$, where $H\times H$ acts by left-right translations (i.e., $(s,t)i=sit^{-1}$), and $\Zz/2\Zz$ acts by inversion. We pass to the semidirect product $\cE_H\rtimes D_H$, in which these permutations of coordinates become inner. Using left-right translations ensures that inner automorphisms of $H$ act by inner automorphisms of the groupoid, and the inversion, which normalises $H\times H$ but does not come from an automorphism of $H$, is included so that no other permutations define automorphisms of $\cE_H\rtimes D_H$: every bijection of $H$ normalising $D_H$ lies in $D_H\Aut(H)$ (Lemma~\ref{lem:normalizer-Q}). Thus, $\Aut(H)$ acts on $\cE_H\rtimes D_H$ by permuting coordinates, and this induces an embedding $\Out(H)\hookrightarrow\Out(\cE_H\rtimes D_H)$. However, $\Out(\cE_H\rtimes D_H)$ is still too large because the diagonal action of $\Aut(\cK)$ is not excluded. There is an identification $\F\cong\Inn(\cK)=\Aut(\cK)$, and we make the action of $\Aut(\cK)$ inner by passing to
\[
\cG_H\coloneqq \cE_H\rtimes(\F\times D_H),
\]
where $\F$ acts diagonally on $\cE_H$. As the diagonal action commutes with permutations of coordinates, $\Aut(H)$ still acts on $\cG_H$, and we obtain an embedding $\Out(H)\hookrightarrow\Out(\cG_H)$ (Proposition~\ref{prop:injection}). The main difficulty is to prove that this embedding is surjective, and this is where the diagonal action of $\F$ is needed. We note that $\cE_H$ and $\cE_H\rtimes D_H$ can be realised as algebraic action groupoids in the sense of \cite{BruceLiI} for suitable actions, whereas $\cG_H$ is not of this form, so the rigidity results of \cite{BruceLiII} do not apply to $\cG_H$ directly.

The proof of surjectivity in Section~\ref{sec:proof} has three steps: an intrinsic characterisation of the isotropy of $\cE_H$ inside $\cG_H$ via a uniform convergence property, which shows that every automorphism of $\cG_H$ preserves $\Iso(\cE_H)$ (Proposition~\ref{prop:intrinsic}); the continuous cocycle superrigidity results of \cite{CJ17,Cohen20,Jiang23} for left-right translation actions of $H\times H$, which allow us to adjust every automorphism of $\cG_H$ by an inner automorphism so that it preserves $\cE_H$ and is compatible with the canonical cocycle $\cG_H\to\F\times D_H$ (Proposition~\ref{prop:recovery-uptoinner}); and the rigidity results of \cite{BruceLiII}, applied to finite powers of $\cK$, which show that, up to inner automorphisms, every automorphism of $\cG_H$ is induced by a permutation of coordinates (Propositions~\ref{prop:cofinite-coordinate-recovery} and~\ref{prop:finite-coordinate}). Such a permutation must normalise $D_H$, so it lies in $D_H\Aut(H)$ by Lemma~\ref{lem:normalizer-Q}, which proves surjectivity.

\subsection*{Acknowledgement}
We are grateful to Xin Li for many helpful discussions about outer automorphism groups of groupoids.

\subsection*{Declaration of AI use}
We obtained Theorem~\ref{thm:B} entirely without the use of AI. We then prompted GPT-6 Astra with a strategy for proving the general realisation theorem. After many iterations both with GPT-6 Astra and Claude Opus 5.5 and Fable 5.1, we obtained a draft proof for Theorem~\ref{thm:A}. We simplified all proofs by replacing AI-drafted arguments with known results whenever possible to ensure all relevant literature is cited appropraitely. We also completely rewrote the proofs.

C. Bruce is supported by a ChatGPT for Academic Researchers plan and a Claude Team plan
for Scientists.

\section{Preliminaries}

\subsection{Notational conventions}
We let $\Nz=\{0,1,\dots\}$, so that $\Nz$ is a monoid under addition.
We write $\Sym(n)$ for the group of permutations of $\{1,2,\dots,n\}$.
Given a set $I$, we let $\Bij(I)$ denote the group of bijections of $I$, and $\Sym(I)$ denote the group of finitely supported bijections of $I$. 
Given a subgroup $H$ of a group $G$, we denote by $C_G(H)$ and $N_G(H)$ the centraliser and normaliser subgroups of $H$ in $G$, respectively. 
When $G$ is acting on a set $I$, we let $G_i$ denote the stabiliser group of $i \in I$. 
For $\varphi \in \Bij(I)$ and a set $\cX$ (possibly with some structure), let $R_\varphi$ denote the bijection (automorphism) on $\cX^I$ defined by $R_\varphi (\chi)_i = \chi_{\varphi^{-1}(i)}$ for $\chi \in \cX^I$ and $i \in I$.

\subsection{Basic facts from dynamics}
In this subsection, we collect some elementary lemmas on dynamical systems that will be used later.
\begin{definition}
    An action $G \acts X$ is topologically transitive if for any nonempty open sets $U, V \subseteq X$, there exists $g \in G$ such that $gU \cap V \neq \emptyset$.
\end{definition}
\begin{lemma}\label{lem:finite-displacement}
Let $G$ be a discrete group acting on a discrete set $I$. Let $X$ be a compact Hausdorff space. Suppose all orbits of $G \acts I$ are infinite. Then, the action $G \acts X^I$ is topologically transitive. 
\end{lemma}
\begin{proof}
    Let $U,V \subseteq X^I$ be non-empty open subsets. We may assume that $U,V$ are of the form
    \[ U = \prod_{i \in S} U_i \times \prod_{i \not\in S} X,\quad V = \prod_{i\in S} V_i \times \prod_{i\not\in S} X\]
    for some finite subset $S \subseteq I$ and nonempty open subsets $U_i,V_i \subseteq X$ for $i \in S$. By \cite[Lemma~2.3]{Neu76}, choose $g \in G$ such that $gS \cap S = \emptyset$. Then, 
    \[ gU \cap V = \prod_{i \in S} V_i \times \prod_{i \in gS} U_{g^{-1}i} \times \prod_{i \not\in S \cup gS} X \neq \emptyset. \]
    Hence, the claim follows. 
\end{proof}

\begin{lemma}\label{lem:general-absence}
    Let $G$ be a discrete group acting on a compact Hausdorff space $X$. Suppose the action $G \acts X$ is topologically transitive, and there is a fixed point $x_0\in X$. Let $S$ be a discrete set equipped with a $G$-action. Then, every continuous equivariant map $X \to S$ is constant. 
\end{lemma}
\begin{proof}
    Let $f \colon X \to S$ be such an equivariant map. Then, $f^{-1}(f(x_0))$ is a non-empty $G$-invariant clopen set of $X$. Hence, $f^{-1}(f(x_0)) = X$. 
\end{proof}

\begin{lemma} \label{lem:general-id}
    Let $X$ be a compact metric space and let $T\colon X \to X$ be a continuous surjection. If $T^n$ converges uniformly to a continuous map, then $T=\id$. 
\end{lemma}
\begin{proof}
    Let $d$ be a metric on $X$ and $x \in X$. Then, 
    \[ \sup_{x \in X} d(Tx,x) = \sup_{x \in X} d(T^{n+1}x, T^nx) \to 0,\]
    so that $T=\id$. 
\end{proof}

\begin{lemma} \label{lem:invariant-clopen}
    Let $X$ be a compact metric space and let $f \colon X \to X$
    be a continuous map with a fixed point $x \in X$. 
    Suppose that $f^n$ uniformly converges to a continuous map on $X$. 
    Then, for every clopen neighbourhood $O \subseteq X$ of $x$,
    there exists a clopen neighbourhood $U \subseteq O$ of $x$ with $f(U) \subseteq U$. 
\end{lemma}
\begin{proof}
    Let $\ell := \lim_{n \to \infty} f^n$. By uniform convergence, choose an integer $N \geq 0$ such that 
    \[
        (f^n)^{-1}(O)=\ell^{-1}(O)
        \qquad (n \geq N).
    \]
    Hence,
    \[
        U := \bigcap_{n=0}^{\infty}(f^n)^{-1}(O)
           = \bigcap_{n=0}^{N}(f^n)^{-1}(O)
    \]
    is clopen. Now we have $x \in U$ and $f(U) \subseteq U$. 
\end{proof}

\subsection{Groupoids, topological full groups, and their outer automorphism groups}
\label{ssec:gpoids}
A locally compact Hausdorff groupoid $\cG$ with range and source maps $\r$ and $\s$ is \emph{\'etale} if $\r$ (or, equivalently $\s$) is a local homeomorphism. The groupoid $\cG$ is \emph{effective} if the interior of its isotropy \[
\Iso(\cG)\coloneqq\{\gamma\in\cG : \r(\gamma)=\s(\gamma)\}
\]
is equal to its unit space $\cG^{(0)}$. It is \emph{minimal} if $\r(\s^{-1}(x))=\{\r(\gamma) : \s(\gamma)=x\}$ is dense in $\cG^{(0)}$ for every $x\in \cG^{(0)}$.
We shall only consider topological groupoids $\cG$ that are \'etale, Hausdorff, minimal, and effective with a Cantor unit space. 

A \emph{cocycle} from $\cG$ to a group is simply a continuous groupoid homomorphism. In the case where $\cG=G\rtimes X$ is the transformation groupoid of an action $G\acts X$ of a discrete group $G$ on the Cantor set $X$, a $\Gamma$-valued cocycle $c\colon G\rtimes X\to\Gamma$ is the same as a cocycle for the action $G\acts X$ in the sense of topological dynamics, i.e., it satisfies
\[
c(gh,x)=c(g,hx)c(h,x)
\]
for all $g,h\in G$ and $x\in X$.

We shall need the following notions of expansiveness and pure infiniteness. An open subset $\cB$ of $\cG$ is called a \emph{bisection} if the range and source maps of $\cG$ are injective on $\cB$.
\begin{definition}[{Nekrashevych \cite[Definition 5.3]{Nek19}}]
The groupoid $\cG$ is said to be \emph{expansive} if there exists a finite family of compact open bisections $\cS =\{\cB_1,\dots,\cB_n\}$ such that finite products of elements in $\cS \cup \cS^{-1}$ form a basis for the topology of $\cG$.
\end{definition}
The following is the groupoid counterpart to pure infiniteness for C*-algebras:
\begin{definition}[{Matui \cite[Definition 4.9]{Mat15}}] The groupoid $\cG$ is said to be \emph{purely infinite} if for any nonempty clopen subset $C \subseteq \cG^{(0)}$, there exist compact open bisections $\cB_0,\cB_1 \subseteq \cG$ such that 
\[ \s(\cB_0)=\s(\cB_1)=C,\ \r(\cB_0) \cup \r(\cB_1) \subseteq C,\ \r(\cB_0) \cap \r(\cB_1) = \emptyset.\]
\end{definition}
For a bisection $\cB \subseteq \cG$, let 
    \[ 
    \pi_\cB \coloneqq \r \circ (\s|_\cB)^{-1} \colon \s(\cB) \to \r(\cB). 
    \]
The map $\pi_\cB$ is called the  \emph{unit map} of $\cB$. 
A compact open bisection $\cB\subseteq\cG$ is said to be \emph{full} when $\mfr(\cB)=\mfs(\cB)=\cG^{(0)}$. When $\cB$ is full, $\pi_\cB$ is a homeomorphism of $\cG^{(0)}$.
\begin{definition}[{Matui \cite[Definition 2.3]{Mat12}}]
  The \emph{topological full group} of $\cG$ is the group of homeomorphisms of $\cG^{(0)}$ given by
  \[
  \F(\cG)=\{\pi_\cB : \cB\subseteq\cG\text{ is a compact open full bisection}\}.
  \]
\end{definition}
Note that for $\pi_{\cB_1},\pi_{\cB_2}\in\F(\cG)$, we have $\pi_{\cB_1}\pi_{\cB_2}=\pi_{\cB_1\cB_2}$, where 
\[
\cB_1\cB_2\coloneqq \{\gamma_1\gamma_2 : \gamma_i\in\cB_i, \s(\gamma_1)=
\r(\gamma_2)\}.
\]
Since $\cG$ is effective, we have $\pi_{\cB_1}=\pi_{\cB_2}$ if and only if $\cB_1=\cB_2$.

We let $\Aut(\cG)$ denote the group of continuous automorphisms of $\cG$, i.e., the group of homeomorphisms $\Phi\colon\cG\to\cG$ such that $\Phi(\gamma\delta)=\Phi(\gamma)\Phi(\delta)$ for $\gamma,\delta\in\cG$ satisfying $\mfs(\gamma)=\mfr(\delta)$. It follows that every $\Phi\in\Aut(\cG)$ satisfies $\mfr(\Phi(\gamma))=\Phi(\mfr(\gamma))$ and $\mfs(\Phi(\gamma))=\Phi(\mfs(\gamma))$ for all $\gamma\in\cG$. We will use this without comment throughout.

Each full bisection $\cB$ gives rise to an automorphism $\Ad_\cB\in\Aut(\cG)$ given by 
\[
\Ad_\cB(\gamma)\coloneqq\left(\s\vert_\cB)^{-1}(\mfr(\gamma)\right)\gamma \left(\s\vert_\cB)^{-1}(\mfs(\gamma))\right)^{-1}.
\]
The map $\F(\cG)\to\Aut(\cG)$ given by $\pi_\cB\mapsto\Ad_\cB$ is a group homomorphism. Since we assume $\cG$ is effective, this map is injective.
\begin{definition}[Bruce--Li--Takeishi {\cite[Definition~3.1]{BLT}}]\label{def:outer-groups}
The group of \emph{inner automorphisms} of $\cG$ is
\[
\Inn(\cG)\coloneqq \{\Ad_\cB : \cB\text{ is a compact open full bisection}\},
\]
and the \emph{outer automorphism group} of $\cG$ is
\[
\Out(\cG)\coloneqq \Aut(\cG)/\Inn(\cG).
\]
\end{definition}
The following result explains the connection between outer automorphism groups of groupoids and outer automorphism groups of topological full groups:
\begin{proposition}[{Matui \cite[Section~3]{Mat15}, Bruce--Li--Takeishi \cite[Proposition~3.7]{BLT}}]
\label{prop:outer-groups}
 There is a canonical isomorphism $\Out(\cG)\cong\Out(\F(\cG))$. 
\end{proposition}

It is easy to see that if $\cG$ is expansive, then $\Aut(\cG)$ (and hence $\Out(\cG)$) is countable.
We tacitly use the fact that the canonical map 
 $\Aut(\cG) \to \Homeo(\cG^{(0)})$,  $\Phi\mapsto\Phi^0\coloneqq \Phi\vert_{\cG^{(0)}}$ is injective (because we assume $\cG$ to be effective). For $\Phi \in \Aut(\cG)$, $h=\Phi^0$, and a bisection $\cB \subseteq \cG$, we have 
\[ \pi_{\Phi(\cB)} = h \pi_\cB h^{-1}. \]
We also use this fact without reference. 

We close this subsection with an observation that is useful when one wants to determine when an automorphism is inner.
\begin{lemma} \label{lem:inner}
 Let $\Phi \in \Aut(\cG)$. Suppose there exists a nonempty compact open bisection $\cU \subseteq \cG$ such that $\r (\s^{-1}(\s(\cU)))= \{\r(\gamma) :\gamma\in\cG, \s(\gamma)\in\s(\cU)\} = \cG^{(0)}$ and $\Phi^0=\pi_\cU$ on $\s(\cU)$. Then, $\Phi \in \Inn(\cG)$. 
\end{lemma}
\begin{proof}
    Let $h=\Phi^0$. 
    It suffices to show that there exists a compact open bisection $\cV \subseteq \cG$ such that $x \in \s(\cV)$ and $h=\pi_\cV$ on $\s(\cV)$. Indeed, if such a bisection $\cV_x$ exists for every $x$, then $\cV=\bigcup_{x \in \cG^{(0)}} \cV_x$ is a compact open full bisection with $h=\pi_\cV$. 
    
    Choose a compact open bisection $\cB \subseteq \cG$ with $\s(\cB) \subseteq \s(\cU)$ and $x \in \r(\cB)$. Then, for $y \in \s(\cB)$, we have 
    \[ h\pi_\cB(y) = \pi_{\Phi(\cB)}h(y) = \pi_{\Phi(\cB)}\pi_\cU(y), \]
    so that we have $h=\pi_{\Phi(\cB)\cU\cB^{-1}}$ on $\s(\Phi(\cB)\cU\cB^{-1})$. 
    Note that $\s(\Phi(\cB)\cU\cB^{-1})$ contains $x$. Indeed, by choosing $y \in \s(\cB)$ with $x=\pi_\cB(y)$, the above calculation shows $\s(\Phi(\cB)) \ni h(y)=\pi_{\cU \cB^{-1}}(x)$. 
\end{proof}

\subsection{Continuous orbit equivalence rigidity}

Our proof of Theorem~\ref{thm:A} builds on several established continuous orbit equivalence rigidity results. In the setting of group actions, we will need a combination of two theorems, one by Jiang \cite{Jiang23} and one by Cohen \cite{Cohen20} (generalising work of Chung--Jiang \cite{CJ17}). In the setting of algebraic semigroup actions, we need a continuous cocycle rigidity result by the first-named author and Li \cite{BruceLiII}.

\begin{theorem}[{Chung--Jiang \cite{CJ17}, Cohen \cite{Cohen20}, Jiang \cite{Jiang23}}]
\label{thm:superrigidity}
Let $H$ be a finitely generated infinite non-virtually cyclic group,
and let $X_0$
be a finite set with at least two elements. Consider the action
$H\times H\acts X_0^H$ given by
\[
    ((s,t)x)_i=x_{s^{-1}it}
    \qquad(s,t,i\in H,\ x\in X_0^H).
\]
For every discrete group $T$ and every continuous cocycle
$c\colon(H\times H)\times X_0^H\to T$, there exist a continuous
map $b\colon X_0^H\to T$ and a group homomorphism
$\eta\colon H\times H\to T$ such that
\[
    b(px)c(p,x)b(x)^{-1}=\eta(p)
    \qquad(p\in H\times H,\ x\in X_0^H).
\]
\end{theorem}
\begin{proof}
Since $H$ is infinite and non-virtually cyclic, the number of ends of $H$ is either 1 or infinite (see \cite[Corollary~1.2.4, Theorem~1.2.5, and Theorem~1.2.6]{Milhalik25}). If $H$ has infinitely many ends, then $H$ contains $F_2$ by \cite[Theorem~1.4.19]{Milhalik25}, so that $H$ is nontorsion and nonamenable. Hence, the result follows by \cite[Theorem~1.2]{Jiang23}. Therefore, we may assume that $H$ has one end.

We write $sxt^{-1} := (s,t)x$ for $s,t \in H$ and $x \in X_0^H$. 
By \cite[Theorem~1.2]{Cohen20} applied to $H \times \{e\} \acts X_0^H$, we have 
a continuous map $b\colon X_0^H\to T$ and a homomorphism $\eta_0\colon H\to T$ such that 
\[
    b(sx)c((s,e),x)b(x)^{-1}=\eta_0(s)
    \qquad(s\in H,\ x\in X_0^H).
\]
Let $\widetilde c(p,x)\coloneqq b(px)c(p,x)b(x)^{-1}$ for $p \in H \times H$ and $x \in X_0^H$. 
Fix $t\in H$, and put $c_t(x)\coloneqq \widetilde c((e,t),x)$ for $x \in X_0^H$. 
The cocycle identity for $\widetilde c$ gives
\begin{align*}
    c_t(sx) &= \widetilde c((e,t),sx) \\
     &= \widetilde c((s,e),xt^{-1}) \widetilde c((e,t),x) \widetilde c((s,e),x)^{-1} \\
     &= \eta_0(s)c_t(x)\eta_0(s)^{-1}
\end{align*}
for $s \in H$ and $x \in X_0^H$. Fix a constant sequence $z \in X_0^H$. 
Since $sz=z$
for every $s\in H$, $c_t(z) \in T$ commutes with every
$\eta_0(s)$. 
Hence, $c_t^{-1}(\{c_t(z)\})$ is a nonempty clopen $H\times\{e\}$-invariant subset of $X_0^H$.
By Lemma \ref{lem:finite-displacement}, the action $H\times\{e\} \acts X_0^H$ is topologically transitive, so that there are no nontrivial invariant clopen subsets. Thus, $X_0^H = c_t^{-1}(\{c_t(z)\})$, which means that $c_t(x)=c_t(z)$ for all $x \in X_0^H$.

Consequently, we have
\begin{align*}
    \widetilde c((s,t),x)
    &= \widetilde c((s,e),xt^{-1}) \widetilde c((e,t),x) \\
    &=\eta_0(s)c_t(x)
    =\eta_0(s)c_t(z)
\end{align*}
for $s,t \in H$ and $x \in X_0^H$. Hence, for every $p \in H \times H$, the value $\widetilde c(p,x)$ does not depend on $x \in X_0^H$. 
Define $\eta\colon H\times H\to T$ by $\eta(p)= \widetilde c(p,x)$. Then, $\eta$ is a group homomorphism by the cocycle identity for $\widetilde c$. 
By construction, we have 
\[
    b(px)c(p,x)b(x)^{-1}=\eta(p)
    \qquad(p\in H\times H,\ x\in X_0^H),
\]
as required.
\end{proof}

Before we can explain the setting for the second rigidity theorem that we shall need, we prepare some generalities on groupoids associated with algebraic actions. 

\subsection{Groupoids attached to algebraic actions of semigroups}
\label{sec:AA}

The groupoid that we construct in the proof of Theorem~\ref{thm:A} is built from algebraic actions combined with a diagonal full group action. Here, we recall some of the background results on the groupoids from algebraic actions that we shall need later. 
We first explain the construction of a groupoid attached to an algebraic action from \cite{BruceLiI}. We specialise to the case of cancellative commutative monoids acting on torsion-free abelian groups, where many things from the general theory simplify.

Let $A$ be a torsion-free abelian group. Suppose that a unital commutative cancellative semigroup $S$ acts faithfully on $A$ by injective endomorphisms $\sigma_s\in\End(A)$ such that
\begin{enumerate}[\upshape(i)]
    \item $\bigcap_{s\in S}\sigma_s(A)=\{0\}$;
    \item there exists $s_0\in S$ such that $\sigma_{s_0}=2\id_A$.
\end{enumerate}
Following \cite[Section~3]{BruceLiI}, we let 
\[
\cC_\sigma\coloneqq \{\sigma_{s_1}^{-1}\sigma_{t_1}\cdots\sigma_{s_m}^{-1}\sigma_{t_m}A : s_i,t_i\in S,m\in\Zz_{>0}\}.
\]
Assume that $[A:\sigma_s(A)]<\infty$ for all $s\in S$ (this is called the finite-index property \cite{BruceLiI}). If $A$ has finite rank, this holds automatically by \cite[Example~7.6]{BruceLiI}. We need the following observation, which is a consequence of $S$ being commutative.
\begin{lemma}\label{lem:C-is-invariant}
For $C\in\cC_\sigma$, we have $\sigma_sC\subseteq C$ for all $s\in S$.
\end{lemma}
\begin{proof}
 We can write each $C\in\cC_\sigma$ as 
 \[
 C=\sigma_{s_1}^{-1}\sigma_{t_1}\cdots\sigma_{s_m}^{-1}\sigma_{t_m}A
 \]
 for some $s_i,t_i\in S$ and $m\in\Zz_{>0}$. 
We proceed by induction on $m$. The case $m=0$ is clear, so suppose that $\sigma_rC\subseteq C$ for all $r\in S$ and all $C\in\cC_\sigma$ which can be written as above for a fixed $m$. Let $C=\sigma_{s_1}^{-1}\sigma_{t_1}\sigma_{s_2}^{-1}\sigma_{t_2}\cdots\sigma_{s_{m+1}}^{-1}\sigma_{t_{m+1}}A$ for some $s_i,t_i\in S$. For $x\in C$, we have $\sigma_{s_1}(x)\in\sigma_{t_1}(D)$, where $D\coloneqq \sigma_{s_2}^{-1}\sigma_{t_2}\cdots\sigma_{s_{m+1}}^{-1}\sigma_{t_{m+1}}A$. Write $\sigma_{s_1}(x)=\sigma_{t_1}(y)$ for some $y\in D$. Now for $r\in S$, we have $\sigma_{s_1}(\sigma_r(x))=\sigma_r(\sigma_{s_1}(x))=\sigma_r(\sigma_{t_1}(y))=\sigma_{t_1}(\sigma_r(y))$. By the induction hypothesis, $\sigma_r(y)\in D$, so that $\sigma_{s_1}(\sigma_r(x))\in \sigma_{t_1}(D)$, i.e., $\sigma_r(x)\in C$.
\end{proof}

By \cite[Proposition~7.2]{BruceLiI}, every $C\in\cC_\sigma$ has finite index in $A$, and we let 
\[
\ol{A}\coloneqq\varprojlim_{C\in\cC_\sigma}A/C
\]
be the associated profinite completion of $A$. By condition (i) above, the canonical map $A\to\ol{A}$ is injective. 

Let $\sS\coloneqq S^{-1}S$ be the Grothendieck group of $S$, and put 
\[
\sA\coloneqq\varinjlim_{s\in S}\{A;\sigma_s\}.
\]
Then, the group $\sS$ acts on the group $\sA$ by automorphisms, so we may form the semi-direct product $\sA\rtimes \sS$.
There is a canonical action $A\rtimes S\acts \ol{A}$, which extends to a partial action $\sA\rtimes \sS\acts\ol{A}$ (see \cite[Section~3]{BruceLiI}).

\begin{definition}[Bruce--Li {\cite[Definition~3.29]{BruceLiI}}]
\label{def:BruceLi-groupoid}
    The groupoid attached to $S\acts A$ is the partial transformation groupoid
    \[
    \cG_{S\acts A}\coloneqq (\sA\rtimes \sS)\ltimes\ol{A}.
    \]
\end{definition}

\begin{theorem}[{Bruce--Li \cite{BruceLiII}}]
\label{thm:BruceLi-rigidity}
In addition to the assumptions above, we assume that $A$ is finitely generated. If $c\colon \cG_{S\acts A}\to \sA\rtimes \sS$ is a continuous cocycle such that $c^{-1}(0,1)=\ol{A}$, then there exist injective homomorphisms $\alpha\colon \sS\to \sS$ and $\beta\colon A\to \sA$ and $C\in\cC_\sigma$ such that 
\begin{equation}
 c((b,1),x)=(\beta(b),1)\quad \text{ for all } b\in C, x\in\ol{C}, 
\end{equation}
and 
\begin{equation}
\label{eqn:equivariance}   \beta(\sigma_s(x))=\sigma_{\alpha(s)}(\beta(x)) \quad \text{ for all }x\in A, s\in S.
\end{equation}
\end{theorem}
\begin{proof}
Let $s_0 \in S$ be as in the assumption (ii).
Since $S$ is commutative, principal constructible subgroups are
cofinal by \cite[Proposition~7.12]{BruceLiI}.
Thus, \cite[Lemmas~3.1, 3.2, and 3.4]{BruceLiII} give
$t\in S$ and $C=\sigma_t(A)$ such that
$c((b,1),\cdot)$, for every $b\in A$, and
$c((0,s_0),\cdot)$ are constant on $\ol C$, and
\[
  f\colon C\longrightarrow\sA\rtimes\sS,
  \qquad f(b)=c((b,1),0),
\]
is an injective homomorphism.
Put $g=c((0,s_0),0)$. Since $\sigma_{s_0}=2\id_A$,
the cocycle identity gives
\[
  g f(b)g^{-1}=f(2b)=f(b)^2
  \qquad(b\in C).
\]
By applying the projection $\pr \colon \sA \rtimes \sS \to \sS$ to both sides, we have $\pr(f(b))=\pr(f(b))^2$, so that $\pr(f(b))=1$. Hence, we have 
$f(b)=(\bar{\beta}(b),1)$ for an injective homomorphism
$\bar{\beta}\colon C\to\sA$, so that 
\[
  c((b,1),x)=(\bar{\beta}(b),1)
  \qquad(b\in C,\ x\in\ol C).
\]
Define
$\alpha(s)=\pr(c((0,s),0))$ for $s\in\sS$. 
By \cite[Lemma~3.18(i)]{BruceLiII}, $\alpha$ is injective.
Since $C$ is $S$-invariant by Lemma~\ref{lem:C-is-invariant},
\cite[Lemma~3.20]{BruceLiII} gives us, for each $b\in C,\ s\in S$, an integer $n\geq 1$ such that 
\[
\bar{\beta}(\sigma_s(nb))
  =\sigma_{\alpha(s)}(\bar{\beta}(nb)).
\]
Since $\sA$ is torsion-free, this implies
\[
  \bar{\beta}(\sigma_s(b))
  =\sigma_{\alpha(s)}(\bar{\beta}(b))
  \qquad(b\in C,\ s\in S).
\]
Define
\[
  \beta(a)=\sigma_{\alpha(t)}^{-1}
  \bigl(\bar{\beta}(\sigma_t(a))\bigr)
  \qquad(a\in A). 
\]
This is an injective homomorphism extending $\bar{\beta}$.
The preceding equivariance identity and commutativity of $S$
show that $\beta(\sigma_s(a))=\sigma_{\alpha(s)}(\beta(a))$
for all $a\in A$ and $s\in S$, completing the proof.
\end{proof}

The partial action $\sA\rtimes \sS \acts\ol{A}$ has a globalisation $\sA\rtimes \sS \acts\ol{\sA}$, where $\ol{\sA}=\varinjlim\{\bar{A};\sigma_s\}$ (see \cite[Section~4]{BKT}).

In the next proposition, we view $S$ as a submonoid of $\End(\Zz)\cong\Zz$.
\begin{proposition}[Bruce--Kubota--Takeishi \cite{BKT}]
\label{prop:BKT}
    If, in addition to the assumptions above, we have $A\cong \Zz$, then $\H_0(\cG_{S\acts A})=\{0\}$, and \begin{equation} 
    \H_1(\cG_{S\acts A})=\begin{cases}
        \Zz & \text{ if } S\subseteq \Zz_{>0},\\
        \Zz/2\Zz & \text{ if } S\cap (-\Zz_{>0})\neq\emptyset .
    \end{cases}
    \end{equation}
\end{proposition}
\begin{proof}
Since $\cG_{S\acts A}$ is equivalent to $(\sA\rtimes \sS) \ltimes\ol{\sA}$, we have $\H_n(\cG_{S\acts A})\cong \H_n(\sA\rtimes \sS,\Zz\sA)$ for every $n\geq 0$, where $\Zz\sA\coloneqq C_c(\ol{\sA},\Zz)$ (see the discussion in \cite[Section~4]{BKT}). 

By \cite[6.8.3]{Weibel}, there is a five-term exact sequence 
\[
\begin{aligned}
  \H_2(\sA\rtimes\sS,\Zz\sA)
  &\longrightarrow \H_2(\sS,\H_0(\sA,\Zz\sA))
  \xrightarrow{d^2_{2,0}} \H_0(\sS,\H_1(\sA,\Zz\sA))\\
  &\longrightarrow \H_1(\sA\rtimes\sS,\Zz\sA)
  \longrightarrow \H_1(\sS,\H_0(\sA,\Zz\sA))
  \longrightarrow 0.
\end{aligned}
\]
Using the identifications from
\cite[Theorem~4.9 and Proposition~4.13]{BKT}, we have
 \begin{equation}
        \H_n(\sA,\Zz\sA)\cong\begin{cases}
         \sA   & \text{ if } n=0,\\
          \Zz_\sign  & \text{ if } n=1,\\
        \end{cases}
    \end{equation}
    where $s\in\sS$ acts on $\sA$ by multiplication by $|s|^{-1}$ and on $\Zz_{\sign}$ by multiplication by $\sign(s)\coloneqq\frac{\det(\sigma_s)}{|\det(\sigma_s)|}$. 
   Let $N\coloneqq 2^\Zz$. Then, it is easy to see that $\H_k(N,\sA)=0$ for all $k\geq 0$ (see \cite[Example 6.1.4]{Weibel})).
   Hence, $\H_p(\sS,\sA)=0$ for every $p\geq0$ by the Lyndon--Hochschild--Serre spectral sequence. 
    Now our five-term exact sequence becomes
\[
  \H_1(\cG_{S\acts\Zz})
  \cong \H_0(\sS,\Zz_{\sign}).
\]
This gives the claimed result for $\H_1(\cG_{S\acts A})$.
\end{proof}

\subsection{A classical realisation theorem for outer automorphism groups}

The groupoid constructed for the proof of Theorem~\ref{thm:A} is based on the following classical realisation theorem for outer automorphism groups. It can be derived easily from \cite[Theorem~D]{Ob96}, and also follows immediately from \cite[Corollary~1.6]{Min09}.

\begin{theorem}[Obraztsov \cite{Ob96}]
\label{thm:group-realsiation}
Let $\Gamma$ be a countable group. Then, there exists an infinite, finitely generated, simple group $H$ such that $\Out(H)\cong\Gamma$.
\end{theorem}

Note that the statement of \cite[Corollary~1.6]{Min09} does not exclude finite groups, but the proof of \cite[Corollary~1.6]{Min09} does produce infinite groups.

\section{General technical lemmas}

In this section, we collect some technical lemmas that will be used later, stated in a general setting. Throughout this section, we fix a groupoid $\cG$ with the standing assumptions from Subsection~\ref{ssec:gpoids}, and we put $X=\cG^{(0)}$.

\begin{lemma}
    \label{lem:diagonal-full-group}
    The following hold:
\begin{enumerate}
    \item For any finite subset $A \subseteq X$, the action $\F(\cG)_{(A)} \acts X \setminus A$ is minimal. Here, 
    \[ \F(\cG)_{(A)} = \{f \in \F(\cG) \colon f(a)=a \mbox{ for all } a\}\]
    is the pointwise stabiliser group of $A$. 
    \item For every $n\geq 1$, pairwise distinct points $x_1,\ldots,x_n\in X$, and pairwise disjoint nonempty open sets $U_1,\ldots,U_n\subseteq X$, there exists $f\in\F(\cG)$ such that
    \[
        f(x_j)\in U_j \qquad (1\leq j\leq n).
        \]
    \item For every finite subset $A\subseteq X$ and every $z\in X\setminus A$, there exists $f\in\F(\cG)$ such that
    \[
        f(a)=a \quad(a\in A), \qquad f(z)\neq z.
    \]
    In particular, $\F(\cG)$ has no fixed point.
\end{enumerate}
\end{lemma}
\begin{proof}
    (1): Fix $x \in X \setminus A$. By minimality of $\cG$, it suffices to show 
    \[ \F(\cG)_{(A)}x \supseteq \cG x \setminus A. \]
    This follows by \cite[Lemma~6.3]{GV26} taking $Z=A$ in their statement. 

    (2): We prove it by induction. The case $n=1$ follows from minimality. Suppose the claim holds for $n$, and choose $\tilde{f} \in \F(\cG)$ with $\tilde{f}(x_j) \in U_j$. We apply (1) to $A=\{\tilde{f}(x_1),\dots,\tilde{f}(x_n)\}$. Since $\tilde{f}(x_{n+1}) \not\in A$, there exists $g \in \F(\cG)_{(A)}$ with $g(\tilde{f}(x_{n+1})) \in U_{n+1} \setminus A$. Thus, $f=g\tilde{f} \in \F(\cG)$ has the desired property. 

    (3): This is immediate by (1). 
\end{proof}

\begin{lemma} \label{lem:continuous-operations}
 Let $I$ be a nonempty set. Equip $X^I$ with the product topology and the
    diagonal $\F(\cG)$-action. If $b \colon X^I \to X$ is an
    $\F(\cG)$-equivariant continuous map, then there exists a unique
    $i \in I$ such that
    \[
        b(x)=x_i \qquad (x=(x_j)_{j\in I}\in X^I).
    \]
\end{lemma}
\begin{proof}
    Choose a nonempty proper clopen subset $C\subseteq X$, and let
    $\varepsilon \colon X\to\{0,1\}$ be its characteristic function.
    Since $\varepsilon\circ b$ is locally constant and $X^I$ is
    compact, there exists a finite set $A\subseteq I$ such that
    \[
        x_j=x'_j \quad(j\in A)
        \quad\Longrightarrow\quad
        \varepsilon(b(x))=\varepsilon(b(x')).
    \]

    We claim that $b(x)=b(x')$ whenever $x_j=x'_j$ for all $j\in A$.
    For such $x,x'$, 
    we also have $f(x)_j=f(x')_j$ for $j \in A$ since the action $\F(\cG) \acts X^I$ is diagonal. 
    Hence, equivariance gives
    \[
        \varepsilon(fb(x))
        =\varepsilon(b(fx))
        =\varepsilon(b(fx'))
        =\varepsilon(fb(x'))
        \qquad(f\in\F(\cG)).
    \]
    If $b(x)\neq b(x')$, Lemma~\ref{lem:diagonal-full-group}
    (2) provides $f\in\F(\cG)$ such that
    \[
        f(b(x))\in C,
        \qquad
        f(b(x'))\in X\setminus C,
    \]
    which is a contradiction. This proves the claim. Moreover, we have $A\neq\emptyset$. 
    Indeed, if $A=\emptyset$, then $C \subseteq X$ is a nontrivial $\F(\cG)$-invariant clopen set, which contradicts minimality of $\F(\cG) \acts X$. 

    Hence, $b$ induces the continuous map $X^A\to X$, which is denoted by $b$ as well.
    Choose $z=(z_j)_{j\in A}\in X^A$ with pairwise distinct
    coordinates, and put $B=\{z_j:j\in A\}$. We have $b(z)\in B$.
    Indeed, if $b(z)\notin B$, then
    Lemma~\ref{lem:diagonal-full-group} (3) gives $f\in\F(\cG)$
    fixing every point of $B$ and such that $f(b(z)) \neq b(z)$, which contradicts
    \[
        b(z)=b(fz)=f(b(z)).
    \]
    Choose $i\in A$ such that $b(z)=z_i$. By equivariance,
    \[
        b(fz)=f(b(z))=f(z_i)=(fz)_i
        \qquad(f\in\F(\cG)).
    \]
    The orbit $\F(\cG) z$ is dense in $X^A$ by Lemma~\ref{lem:diagonal-full-group} (2). Hence, $b(x)=x_i$ for all $x \in X^A$, and thus for all $x \in X^I$.  Finally, the
    index $i$ is unique because $X$ has at least two points.
\end{proof}

\begin{lemma} \label{lem:locally-const}
 Suppose that $\cG$ is expansive, and let $Z$ be a Cantor set. Let $\Phi \in \Aut(\cG \times Z)$ and put $h=\Phi^{0}$. Suppose $h$ is of the form $h(x,z)=(h_z(x),z)$ for $x \in X$ and $z \in Z$, where $h_z \colon X \to X$ is a map. Then, there exist a partition $Z = \bigsqcup_{l=1}^m C_l$ and $\Phi_l \in \Aut(\cG)$ for each $l =1,\dots,m$ such that 
    \[ \Phi(\gamma,z) = (\Phi_l(\gamma),z) \qquad (\gamma \in \cG, z \in C_l).\]
\end{lemma}
\begin{proof}
    For each $z \in Z$, there is $\Phi_z \in \Aut(\cG)$ such that 
    \begin{equation} \label{eqn:locally-const}
        \Phi(\gamma,z)=(\Phi_z(\gamma),z) \qquad (\gamma \in \cG).
    \end{equation}
    Indeed, if $\Phi(\gamma,z)=(\gamma',z')$, then
    \[
    (s(\gamma'),z')=\Phi^{0}(s(\gamma),z)=(h_z(s(\gamma)),z),
    \]
    so $z'=z$. The same argument applies to $\Phi^{-1}$, so that $\Phi(\cG \times \{z\})=\cG \times \{z\}$, which implies the claim. 

    Choose compact open bisections $\cB_1,\ldots,\cB_n$ whose products generate a basis of the topology of $\cG$. For each $i$, let $\cU_i=\Phi(\cB_i\times Z)$. 
    For each $i$, choose compact open bisections $\cD_{ir} \subseteq \cG$ and compact open subsets
    $E_{ir} \subseteq Z$ such that 
    \[
        \cU_i=\bigcup_{r=1}^{N_i}(\cD_{ir}\times E_{ir})
    \]
    by compactness of $\cU_i$. By the property \eqref{eqn:locally-const}, we have 
    \[
        \Phi_z(\cB_i)=\bigcup_{\{r:\ z\in E_{ir}\}}\cD_{ir}
    \]
    for each $i$ and $z \in Z$. Let $Z = C_1 \sqcup \dots \sqcup C_m$ 
    be the decomposition of $Z$, where each $C_l$ is of the form 
    \[ \bigcap_{(i,r) \in F} E_{ir} \cap \bigcap_{(i,r) \not\in F} E_{ir}^c, \]
    where $F$ is a subset of $\bigcup_{i} \{i\} \times \{1,\dots,N_i\}$. Then, for $z, z' \in C_l$ and for every $i,r$, we have $z \in E_{ir}$ if and only if $z' \in E_{ir}$ by definition. Thus, for $z,z'\in C_l$, we have $\Phi_z(\cB_i)=\Phi_{z'}(\cB_i)$ for every $i$.
    Hence, for $z,z'\in C_l$, $\Phi_z(U)=\Phi_{z'}(U)$ for every clopen subset $U \subseteq \cG$ because products of the $\cB_1,\dots,\cB_n$ generate the topology and $\Phi_z$ preserves groupoid operations. Therefore, $\Phi_z=\Phi_{z'}$ for $z,z'\in C_l$, which completes the proof. 
\end{proof}

\section{The acting group $D_H$}

From here until the end of Section~\ref{sec:proof}, we will fix an infinite, finitely generated, simple group $H$. For the proof of Theorem~\ref{thm:A}, we will take $H$ from Theorem~\ref{thm:group-realsiation}.

\begin{definition}
    Let \[D_H=(H\times H) \rtimes \Zz/2\Zz,\] where $\Zz/2\Zz$ acts on $H\times H$ by the flip.
\end{definition}

 Denote the generator of $\Zz/2\Zz$ by $\mff$. Define an action $D_H \acts H$ by 
\[ (s,t)i = sit^{-1} \mbox{ for } s,t \in H, \mbox{ and } \mff(i) =i^{-1}.\]

In this section, we collect group-theoretic lemmas that are related to $D_H$ and the action $D_H \acts H$. 

\begin{lemma} \label{lem:QI-infinite}
The action $D_H \acts H$ is faithful and transitive. Moreover, for any $g \in D_H\setminus\{1\}$, the set 
\[ M_g = \{ i \in H \colon gi \neq i\}\]
is infinite. 
\end{lemma}
\begin{proof}
Transitivity is obvious. Let $s,t \in H$ and suppose $(s,t)i=i$ for all $i \in H$. Then, by letting $i=e$, we know that $s=t$. Then, $s$ is central. Since $H$ is simple, its centre is trivial, so that $s=t=e$. Suppose $(s,t)i^{-1}=i$. Similarly, we obtain $s=t$ and $si^{-1}s^{-1}=i$ for all $i \in H$. This means that the map $i \mapsto i^{-1}$ is an (inner) automorphism of $H$, which implies that $H$ is abelian. This cannot happen. Therefore, the action is faithful. 

Since $H$ is infinite and simple, $H$ has no proper subgroup of finite index. Indeed, if $K \leq H$ is of finite index, then there is a homomorphism $H \to \Sym(H/K)$, which cannot be faithful because $\Sym(H/K)$ is a finite group. In particular, the centraliser $C_H(s) \leq H$ is of infinite index when $s \in H \setminus \{e\}$. 
Let $A \subseteq H$ be the set of fixed points of $g=((s,t), 1) \in D_H$, where $(s,t) \in H\times H$. 
Suppose $A$ is nonempty and let $k \in A$. 
Then, we have $A = C_H(s)k$. Indeed, if $i \in C_H(s)$, then 
\[ s(ik) = isk =(ik)t\]
so that $ik \in A$. Conversely, if $j \in A$, then 
\[ s^{-1}(jk^{-1}) = jt^{-1}k^{-1} = (jk^{-1})s^{-1} \]
so that $jk^{-1} \in C_H(s)$. 
By the same argument, we have $A= kC_H(t)$. Hence, $M_g = H \setminus A$ is infinite if either $s \neq 1$ or $t \neq 1$.  

Let $g=((s,t),\mff) \in D_H$ and let $A$ be the set of fixed points of $g$. The case $s \neq t^{-1}$ reduces to the former case because $g^2 = (st,ts)$. Suppose $t=s^{-1}$. For $i \in H$, we have $i \in A$ if and only if 
\[ si^{-1}s=i \]
so that $(s^{-1}i)^2=e$. Now we have $M_g = s\{u \in H \colon u^2 \neq e\}$. Since $H$ is nonabelian, there exists $k \in H$ such that
$k^2 \neq e$; indeed, a group in which every element has square
$e$ is abelian. The conjugacy class of $k$ is infinite because
$C_H(k)$ has infinite index, and every conjugate of $k$ has
square different from $e$. Hence, the set
$\{u \in H \colon u^2 \neq e\}$ is infinite, so that $M_g$ is infinite.
\end{proof}

The group $H\times H$ acts on $H$ by $(s,t)i\coloneqq sit^{-1}$. Consider the associated actions $H\times H \acts \Zz_2^H$ and $(H\times H)_i \acts \Zz_2^{H \setminus \{i\}}$, where $(H\times H)_i$ is the isotropy group of $i \in H$. 

\begin{lemma} \label{lem:mixing}
The actions $H\times H \acts \Zz_2^H$ and $(H\times H)_i \acts \Zz_2^{H \setminus \{i\}}$ are topologically transitive. 
\end{lemma}
\begin{proof}
Topological transitivity of $H\times H \acts \Zz_2^H$ directly follows from Lemma~\ref{lem:finite-displacement} since $H$ is infinite. 
We consider the case $(H\times H)_e \acts \Zz_2^{H \setminus \{e\}}$. Since $(H\times H)_e$ coincides with the image of $H$ under the diagonal embedding, the orbit of $i \in H\setminus\{e\}$ under the action of $(H\times H)_e$ is the conjugacy class of $i$. Since there is a one-to-one correspondence between $H/C_H(i)$ and $(H\times H)_e\cdot i$, the orbit $(H\times H)_e \cdot i$ is infinite because $C_H(i)$ is of infinite index by simplicity of $H$. 
Hence, by Lemma~\ref{lem:finite-displacement} applied to $(H\times H)_e \acts H \setminus\{e\}$, the action $(H\times H)_e \acts \Zz_2^{H \setminus \{e\}}$ is topologically transitive. 
Now the claim for general $i \in H$ follows since the dynamical system $(H\times H)_i \acts \Zz_2^{H \setminus \{i\}}$ is conjugate to $(H\times H)_e \acts \Zz_2^{H \setminus \{e\}}$ by transitivity of $H \times H \acts H$ from Lemma~\ref{lem:QI-infinite}. 
\end{proof}

The proof of the following lemma is straightforward and is therefore omitted: 
\begin{lemma}\label{lem:subgroups}
   The only proper nontrivial normal subgroup of $D_H$ is $H\times H$.
\end{lemma}

We regard $D_H \subseteq \Bij(H)$ from faithfulness in Lemma~\ref{lem:QI-infinite}. 
\begin{lemma} \label{lem:normalizer-Q}
 We have 
\[ N_{\Bij(H)}(D_H)/D_H \cong \Out(H).\]
\end{lemma}
\begin{proof}
By Lemma~\ref{lem:subgroups}, the only nontrivial proper normal subgroup of $D_H$ is $H\times H$. Hence, we have $N_{\Bij(H)}(D_H) \subseteq N_{\Bij(H)}(H\times H)$. In addition, it is easy to see that 
the only nontrivial proper normal subgroups of $H\times H$ are $H \times \{e\}$ and $\{e\} \times H$. Hence, any automorphism of $H\times H$ either fixes each $H$ or interchanges the two copies of $H$. 

We show that $N_{\Bij(H)}(D_H)=D_H\Aut(H)$, where the right hand side denotes the subgroup generated by $D_H$ and $\Aut(H)$. 
Let $\theta\in N_{\Bij(H)}(D_H)$.  Since $N_{\Bij(H)}(D_H) \subseteq N_{\Bij(H)}(H\times H)$, we have $\Ad_\theta \in \Aut(H \times H)$. 
By applying a left-translation from $H\times H \subseteq D_H$, we may assume that $\theta(e)=e$. 
First, consider the case that $\Ad_\theta$ fixes each $H$, i.e., 
\[ \theta (s,t) \theta^{-1} = (\varphi(s), \psi(t)) \]
for some $\varphi, \psi \in \Aut(H)$. Then, we have
\[ \theta(st^{-1}) = \varphi(s)\psi(t)^{-1}\]
for all $s,t \in H$ by looking at the action at $e \in H$. Hence,  $\varphi=\psi=\theta$. 
Next, consider the case that $\Ad_\theta \in \Aut(H \times H)$ interchanges the two factors of $H$, i.e., 
\[ \theta (s,t) \theta^{-1} = (\varphi(t), \psi(s)) \]
for some $\varphi, \psi \in \Aut(H)$. Then, we have
\[ \theta(st^{-1}) = \varphi(t)\psi(s)^{-1}\]
for all $s,t \in H$, which implies that $\varphi \mff=\psi \mff=\theta$. 
Thus, in either case, $\theta \in D_H \Aut(H)$. Conversely, 
every $\alpha\in\Aut(H)$ satisfies
\[
    \alpha(s,t)\alpha^{-1}=(\alpha(s),\alpha(t))
    \qquad (s,t\in H)
\]
and commutes with $\mff$.
Hence, we have 
$\Aut(H)\subseteq N_{\Bij(H)}(D_H)$, so that 
$D_H \Aut(H)\subseteq N_{\Bij(H)}(D_H)$. Hence, the claim follows. Note that $\Aut(H)$ normalizes $D_H$ in $D_H\Aut(H)$. 

It remains to show $\Aut(H)\cap D_H = \Inn(H)$.
Let $\alpha\in\Aut(H)\cap D_H$, and write
$\alpha=(s,t)\mff^\varepsilon$ for some $s,t\in H$ and
$\varepsilon\in\{0,1\}$. 
Then, we have 
\[ \alpha(x) = sx^{(-1)^\varepsilon} t^{-1} \qquad (x \in H). \]
Since $\alpha(e)=e$, we have $s=t$, and since $\alpha(xy)=\alpha(x)\alpha(y)$, we have $\varepsilon=0$. Hence, 
\[
    \alpha(x)=sxs^{-1}
    \qquad (x\in H).
\]
Conversely, every inner automorphism of $H$ is represented by an
element $(s,s)\in H\times H$.
Therefore,
\[
    \Aut(H)\cap D_H=\operatorname{Inn}(H).
\]
The inclusion $\Aut(H)\subseteq N_{\Bij(H)}(D_H)$ consequently
induces an isomorphism
\[
    \Aut(H)/\operatorname{Inn}(H)
    \xrightarrow{\;\cong\;}
    N_{\Bij(H)}(D_H)/D_H,
\]
which proves the assertion. 
\end{proof}

\section{Construction and basic properties of the groupoid}

\subsection{The algebraic action groupoid $\cK$ and its topological full group}
\begin{definition}
 We let $\cK$ denote the groupoid attached to the multiplicative algebraic semigroup action $\{\pm 1\}\times 2^\Nz \acts\Zz$, and put $L_2 \coloneqq \{\pm 1 \} \times 2^\Zz$.   
\end{definition}
The group $L_2$ acts naturally by multiplication on $\Zz[1/2]$ and on the field $\Qz_2$ of $2$-adic numbers. The additive group of $\Zz[1/2]$ acts naturally on $\Qz_2$ by translation, so we get an action of the semi-direct product $\Zz[1/2] \rtimes L_2$ on $\Qz_2$. Then, 
\[ 
\cK=(\Zz[1/2] \rtimes L_2) \ltimes \Zz_2
\]
is the reduction of the transformation groupoid $(\Zz[1/2] \rtimes L_2) \ltimes \Qz_2$ to the compact open subring $\Zz_2$ of $2$-adic integers in $\Qz_2$. We shall simply say a \emph{coset} of $\Zz_2$ to mean a coset of a subgroup of the form $2^j\Zz_2$ for some $j\geq 0$.

\begin{proposition}\label{prop:K-properties}
 The groupoid $\cK$ is effective, minimal, purely infinite and expansive.  
\end{proposition}
\begin{proof}
Minimality and pure infiniteness of $\cK$ follow from \cite[Corollary 7.4]{BruceLiI} and \cite[Theorem~4.22]{BruceLiI}.
Effectiveness of $\cK$ follows from \cite[Corollary~4.18]{BruceLiI}.

We now prove expansiveness.
Consider the compact open
bisections 
\[
\cA\coloneqq \{(1,1)\}\times\Zz_2,\quad \cB\coloneqq \{(0,2)\}\times \Zz_2,\quad \cC\coloneqq \{(0,-1)\}\times\Zz_2,
\]
which correspond to
\[
x\mapsto x+1,\qquad x\mapsto 2x,\qquad x\mapsto -x,
\]
respectively. Then, $\cA\cup\cB\cup\cC$ is a compact generating set for $\cK$. Put $\fS\coloneqq\{\cA,\cB,\cC\}$.

For every $n\geq1$ and $0\leq a<2^n$, we have
\[
s\bigl(\cB^{-n}\cA^{-a}\bigr)=a+2^n\Zz_2.
\]
These sets form a basis for the topology of $\Zz_2$. Since the source
of every word in $\fS\cup\fS^{-1}$ is open, the
source sets of such words form a basis for $\Zz_2$. By
\cite[Proposition~5.5]{Nek19}, the family $\fS$ is expansive.
Hence, $\cK$ is expansive.
\end{proof}

\begin{lemma} \label{lem:isotropy}
    Let $x \in \Zz_2$. Then, we have 
    \[ \cK_x^x \cong \begin{cases}
        \Zz/2\Zz \times \Zz & (x \in \Zz) \\
        \Zz & (x \in (\Qz \setminus \Zz[1/2]) \cap \Zz_2)\\
        1 & (x \in \Zz_2 \setminus \Qz). 
    \end{cases}\]
\end{lemma}
\begin{proof}
    Let $x \in \Zz_2$. For $(b,s) \in \Zz[1/2] \rtimes L_2$, if $(b,s,x) \in \cK_x^x$, then 
    \begin{equation} \label{eqn:isotropy}
        b+sx=x,
    \end{equation}
    so that $x$ is rational unless $(b,s)=(0,1)$. Hence, $\cK_x^x=1$ if $x \in \Zz_2 \setminus \Qz$. For given $x$ and $s$, $b$ is uniquely determined from Equation~\eqref{eqn:isotropy} if $(b,s,x) \in \cK_x^x$. Hence, the homomorphism 
    \begin{equation} \label{eqn:isotropy2}
        \cK_x^x \to L_2, \qquad (b,s,x) \mapsto s
    \end{equation}
    is injective. If $x \in \Zz$, the map \eqref{eqn:isotropy2} is surjective, so that $\cK_x^x \cong L_2 \cong \Zz/2\Zz \times \Zz$. Hence, the only remaining case is $x \in (\Qz\setminus \Zz) \cap \Zz_2 = (\Qz \setminus \Zz[1/2])\cap \Zz_2$. 

    Let $x \in \Qz \setminus \Zz[1/2]$ and let $x=m/n$, where $n$ is an odd positive integer. Choose the minimum $k \in \Zz$ with $k>1$ such that $2^k \equiv 1 \pmod{n}$. Then, 
    any $k'>1$ with $2^{k'} \equiv 1 \pmod{n}$ is a multiple of $k$. 

    Suppose $-1$ does not belong to the subgroup of $(\Zz/n\Zz)^*$ which is generated by $2$. 
    Choose $l \in \Zz$ with $nl=1-2^k$. Then, 
    \[ x = 2^kx + ml. \]
    Since there is no $k' > 1$ with $2^{k'} \equiv -1 \pmod{n}$ by assumption, the image of the map \eqref{eqn:isotropy2} is $2^{k\Zz}$. 

    Suppose $-1$ belongs to the subgroup of $(\Zz/n\Zz)^*$ which is generated by $2$. 
    Then, $k$ is even because the cyclic group generated by $2$ in $(\Zz/n\Zz)^*$ contains the order 2 element $-1$. Moreover, 
    we have $2^{k/2} \equiv -1 \pmod{n}$, since $2^{k/2}$ is the unique element of order 2 in the cyclic group.    
    Let $k=2l$. Then, $l$ is the minimum positive integer with $2^{l} \equiv -1 \pmod{n}$. By the same argument, the image of the map \eqref{eqn:isotropy2} is equal to $(-2^l)^{\Zz}$, which completes the proof. 
\end{proof}

We shall write $\F = \F(\cK)$ throughout this paper.

\begin{proposition}\label{prop:F-fg}
The topological full group $\F$ is finitely generated.
\end{proposition}
\begin{proof}
Proposition~\ref{prop:K-properties} combined with \cite[Theorem~4.16]{Mat15} and \cite[Theorem~4.1]{Nek19} implies that the commutator subgroup $[\F,\F]$ of $\F$ is equal to the alternating group $\A(\cK)$ as defined in \cite{Nek19}.
Now, \cite[Theorem~1.2]{Nek19} and Proposition~\ref{prop:K-properties} imply that $[\F,\F]=\A(\cK)$ is finitely generated, so to prove that $\F$ is finitely generated, it suffices to show that $\F_{\mathrm{ab}}$ is finite.

By Proposition~\ref{prop:BKT}, we have
\[
\H_0(\cK)=0,
\qquad
\H_1(\cK)
\cong\Zz/2\Zz.
\]
As $\cK$ is minimal and purely infinite, Li's AH exact sequence \cite[Corollary~6.14]{Li25} applies and gives
\[
\F_{\mathrm{ab}}
\cong \H_1(\cK)
\cong\Zz/2\Zz.
\]
Thus, $[\F,\F]$ has index two in $\F$, proving finite generation.
\end{proof}

\begin{proposition}
\label{prop:outer}
We have $\Out(\cK)=\{e\}$.
\end{proposition}  

\begin{proof}
Fix $\Phi\in\Aut(\cK)$, and put $h=\Phi^0$. By Lemma~\ref{lem:isotropy}, we have $h(\Zz)=\Zz$. Let $c:\cK\to \Zz[1/2]\rtimes L_2$ be the canonical cocycle composed with $\Phi$. Then, $c$ is continuous and $c^{-1}(\{(0,1)\})=\Zz_2$.

By Theorem~\ref{thm:BruceLi-rigidity}, there exists $N\geq0$ and an injective additive homomorphism $\beta:2^N\Zz\to \Zz[1/2]$ such that
\[
 c((m,1),0)=(\beta(m),1)\qquad(m\in2^N\Zz).
\]
Since $((m,1),0)$ has source $0$ and range $m$, we see that $h(m)=h(0)+\beta(m)$.
Since $\beta$ is additive on $2^N\Zz$ and $2^N\Zz$ is dense in $U:=2^N\Zz_2$, we have
\[
 h(x)=h(0)+\frac{\beta(2^N)}{2^N}x\qquad(x\in U),\qquad h(U)=h(0)+\frac{\beta(2^N)}{2^N}U.
\]
We show that $a := \beta(2^N)/2^N \in L_2$. Since $h(U)$ is a clopen neighbourhood of $h(0)$, choose $M>0$ such that $h(0) + 2^M \in h(U)$. Since $h(0)+2^M \in \Zz$, we have 
\[ h^{-1}(h(0)+2^M) = \frac{2^M}{a} \in \Zz. \]
Hence, $a \in \Zz[1/2]^*=L_2$. Now 
lemma~\ref{lem:inner} implies that $\Phi$ is inner.
\end{proof}

We let $\cG_2$ denote the Cuntz groupoid, i.e., the Deaconu--Renault groupoid of the one-sided full $2$-shift $\sigma\colon \{0,1\}^\Nz\to\{0,1\}^\Nz$ given by $\sigma(x)_i= x_{i+1}$.
\begin{lemma} \label{lem:G2-sub}
The groupoid $\cG_2$ is an open subgroupoid of $\cK$ with the same unit space. In particular, Thompson's group $V$ is a subgroup of $\F$. 
\end{lemma}
\begin{proof}
 The groupoid $\cG_2$ is the torsion subgroupoid of the groupoid $\cG_{\Nz\acts \Zz}$ from Definition~\ref{def:BruceLi-groupoid} for the algebraic action $\Nz\acts \Zz$ given by multiplication by $2$, see \cite[Section~6]{BKT}. Since $\cG_{\Nz\acts \Zz}$ is canonically a clopen subgroupoid of $\cK$, the result follows.
\end{proof}

\begin{lemma}\label{lem:characteristic-factors}
Every automorphism of $\F\times D_H$ preserves
$\F$, $H\times H$, and $D_H$.
\end{lemma}
\begin{proof}
By Proposition~\ref{prop:K-properties} and \cite[Theorem~4.16]{Mat15}, the commutator subgroup $[\F,\F]$ is nonabelian simple. Now $C_{\F}([\F,\F])$ is normal in $\F$ and intersects $[\F,\F]$ trivially, so \cite[Theorem~4.16]{Mat15} implies that $C_{\F}([\F,\F])$ is trivial.

Fix $\alpha\in\Aut(\F\times D_H)$, and let $\pi_{D_H}$
be the canonical projection onto $D_H$. Then,
$\pi_{D_H}(\alpha([\F,\F]))$ is a normal subgroup of $D_H$
and a quotient of the simple group $[\F,\F]$.
By Lemma~\ref{lem:subgroups}, the only nontrivial normal
subgroups of $D_H$ are $H\times H$ and $D_H$, neither
of which is simple. Thus, $\pi_{D_H}(\alpha([\F,\F]))=1$,
so that $\alpha([\F,\F])\subseteq\F$.
Since $[\F,\F]$ is normal in $\F\times D_H$,  $\alpha([\F,\F])$ is normal in $\F$, so that $[\F,\F]\subseteq \alpha([\F,\F])$ by \cite[Theorem~4.16]{Mat15}.
Applying the same argument to $\alpha^{-1}$ gives
$\alpha([\F,\F])=[\F,\F]$.

It follows that $\alpha$ preserves
\[
    C_{\F\times D_H}([\F,\F])=D_H.
\]
Since $D_H$ has trivial centre, $\alpha$ also preserves
\[
    C_{\F\times D_H}(D_H)=\F.
\]
Finally, $H\times H$ is the unique proper normal subgroup of $D_H$ by Lemma~\ref{lem:subgroups}, and $D_H/(H\times H)$ is abelian, so that $[D_H,D_H]=H\times H$. Hence, $\alpha$ preserves $H\times H$ as well.
\end{proof}

\subsection{The groupoids $\cE_H$ and $\cG_H$}

\begin{definition}
\label{def:EH}
We let $\cE_H$ be the restricted product of $\cK$ over $H$, i.e., 
\[ 
\cE_H = \left\{ (g_i)_{i \in H} \in \prod_H \cK \colon g_i \in \Zz_2 \mbox{ for all but finitely many } i\right\}. 
\]
\end{definition}
Note that $\cE_H$ has unit space $X\coloneqq \Zz_2^H$.
The topology of $\cE_H$ is the restricted product topology, so that basic bisections are 
\[ \prod_{i \in A} \cU_i \times \prod_{i \not\in A} \Zz_2,\]
where $\cU_i \subseteq \cK$ are compact open bisections. 

We let $\F$ act diagonally on $\cE_H$ through $\F \subseteq \Aut(\cK)$, and denote the automorphism induced by $f\in\F$ again by $f$. Recall that the action $D_H \acts H$ is defined by 
\[ (s,t)i = sit^{-1} \mbox{ for } (s,t) \in H \times H, \mff(i)=i^{-1}. \]
 
Consider the action $\F\times D_H \acts \cE_H$ by $fR_q$ for $f \in \F$ and $q \in D_H$. 
Note that $\F\times D_H$ leaves $X$ invariant, so we also have an action $\F\times D_H\acts X$. We need a technical observation about this action.
Recall that for $f \in \F$, the support of $f$ is defined by 
\[ 
\supp f := \overline{\{x \in \Zz_2 \mid f(x) \neq x\}}.
\]
\begin{lemma}\label{lem:normal-subgroups}
    Every nontrivial normal subgroup of $\F\times D_H$ contains a non-identity element that has a fixed point with respect to the action $\F\times D_H \acts X$. 
\end{lemma}
\begin{proof}
    Let $N$ be a nontrivial normal subgroup of $\F\times D_H$, and let $(f,q) \in N \setminus \{1\}$. If $f=1$, then for any $z \in X$, the constant sequence $(z)_{i \in H}$ is fixed by $(1,q)$, so that we may assume $f \neq 1$. We can choose a coset $C \subseteq \Zz_2$ with $C \cap f(C) = \emptyset$ and $C \sqcup f(C) \subsetneq \Zz_2$. Choose $k \in \F\setminus\{1\}$ such that $\supp k \subseteq C$. Then, the commutator
    \[ [(f,q),(k,1)] = (fkf^{-1}k^{-1},1)\]
    belongs to $N$ because $(k,1)(f,q)^{-1}(k,1)^{-1} \in N$ by normality. Since $\supp fkf^{-1} \subseteq f(C)$, $fkf^{-1}$ commutes with $k^{-1}$, and $\supp fkf^{-1}k^{-1} \subseteq C \sqcup f(C)$.  Therefore, $fkf^{-1}k^{-1}$ fixes $z \in \Zz_2 \setminus (C \sqcup f(C))$ so that $[(f,q),(k,1)]$ fixes the constant sequence $(z)_{i \in H}$ for $z \in \Zz_2 \setminus (C \sqcup f(C))$. 
\end{proof}

\begin{definition}
\label{def:GH}
    We let $\cG_H = \cE_H \rtimes (\F\times D_H)$.
\end{definition}

Note that the groupoid operation is given by 
\begin{align*}
s(g,w)=w^{-1}s(g),\, r(g,w) = r(g),\,  
(g,w)(g',w')=(gw(g'), ww'),\, (g,w)^{-1}=(w^{-1}(g^{-1}),w^{-1}). 
\end{align*}
For $w \in \F\times D_H$, let $\cB(w)$ denote the full bisection 
\[ \cB(w) := \{(wx,w) \colon x \in X\} \subseteq \cG_H.\]

The following lemma describes the unit maps of bisections of \(\mathcal G_H\), providing the foundation for the arguments in the next section.
\begin{lemma} \label{lem:bisection}
    Let $\cB \subseteq \cG_H$ be a bisection. Then, for any $x \in s(\cB)$, there exist an open neighbourhood $O \subseteq X$ of $x$, a finite subset $S \subseteq H$, 
    $(d_i, s_i) \in \Zz[1/2] \rtimes L_2$ for each $i \in H$, $f \in \F$, and $q \in D_H$      
    such that 
    $(d_i, s_i)=(0,1)$ for $i \not\in S$ and 
    \begin{equation} \label{eqn:unit-map}
        \pi_\cB(y)_i = s_if(y_{q^{-1}i}) + d_i \qquad (y \in O, i \in H).  
\end{equation} 
\end{lemma}
\begin{proof}
    Let $\gamma = (s|_\cB)^{-1}(x)$. By replacing $\cB$ with a smaller bisection, we may assume that 
    \begin{equation} \label{eqn:rest-prod}
        s(\cB) = \prod_{i \in S} C_i \times \prod_{i \not\in S} \Zz_2,
    \end{equation} 
    where $C_i \subseteq \Zz_2$ is a coset. We put $C_i := \Zz_2$ for $i \not\in S$. 
    Furthermore, we may assume that there exist $s_i \in L_2$, $d_i \in \Zz[1/2]$, $f \in \F$ and $q \in D_H$ such that 
$\delta \in \cB$ is of the form $\delta = ((d_i, s_i, f(y_{q^{-1}i}))_{i \in H}, f, q)$ with $y_i \in C_i$. We may also  assume that 
$(d_i, s_i) = (0,1)$ for $i \not\in S$. For such $\delta\in\cB$, we have
\begin{equation} 
s(\delta)_i = y_i,\ r(\delta)_i = s_if(y_{q^{-1}i}) + d_i.
\end{equation}
Hence, the unit map of $\cB$ is of the form~\eqref{eqn:unit-map}. 
\end{proof}

We close this section by establishing several properties of $\cG_H$, including effectiveness, minimality, expansiveness, and pure infiniteness:
\begin{proposition}
\label{prop:GH}
The groupoids $\cE_H$ and $\cG_H$ are minimal, effective, Hausdorff, second countable, locally compact, purely infinite, and ample with Cantor unit space. Moreover, $\cG_H$ is expansive.
\end{proposition}
\begin{proof}
 In general, a finite product of purely infinite minimal groupoids is also purely infinite and minimal. Thus, pure infiniteness and minimality of $\cE_H$ and $\cG_H$ follow from Proposition~\ref{prop:K-properties}. It is also clear from Proposition~\ref{prop:K-properties} that $\cE_H$ is effective.
    
We now prove effectiveness for $\cG_H$. Let $\gamma$ be an interior point of  $\Iso(\cG_H)$. By Lemma~\ref{lem:bisection} applied to $x=s(\gamma)$, we can choose a bisection $\cB\subseteq\Iso(\cG_H)$ containing $\gamma$ such that $\pi_\cB$ is of the form~\eqref{eqn:unit-map} for some finite set $S \subseteq H$, $(d_i, s_i) \in \Zz[1/2] \rtimes L_2$ for $i \in H$, $f \in \F$, and $q \in D_H$. In addition, we may assume that $s(\cB)$ is of the form~\eqref{eqn:rest-prod}.

Suppose $q \neq 1$. By Lemma~\ref{lem:QI-infinite}, 
\[ M_q = \{ i \in H \colon q^{-1}i \neq i\}\]
is infinite. Since $S \cup qS$ is finite, choose $i \in M_q \setminus (S \cup qS)$. 
Let $j=q^{-1}i$. By \eqref{eqn:unit-map}, $f(x_j)=x_i$ for all $x \in s(\cB)$. Since $i,j \not\in S$, $x_i$ and $x_j$ can be chosen arbitrarily from $\Zz_2$, which is a contradiction. Hence, $q=1$. Similarly, choose $i \in H \setminus S$. By Equation~\eqref{eqn:unit-map}, we have $f(x_i)=x_i$ for all $x_i \in \Zz_2$, which implies $f=1$. Now effectiveness of $\cG_H$ follows from effectiveness of $\cK$.
    
We now prove expansiveness for $\cG_H$. For a bisection $\cU \subseteq \cK$, denote 
\[ \cU^{(i)} := \{ (g_j)_{j \in H} \in \cE_H \colon g_i \in \cU,\ g_j \in \Zz_2 \mbox{ for } j \neq i\}.\]
Since $\cK$ is expansive by Proposition~\ref{prop:K-properties}, let $\fS = \{ \cS_1,\dots,\cS_n\}$ be a family of compact open bisections with $\cS_1=\Zz_2$ whose products generate the topology of $\cK$.
Let $\cF$ and $\cQ$ denote finite generating sets of $\F$ and $D_H$, respectively by Proposition~\ref{prop:F-fg}. 
Then, since the action $D_H \acts H$ is transitive by Lemma~\ref{lem:QI-infinite}, 
\[ \fS_{\cG_H} := \{ \cS_1^{(e)},\dots,\cS_n^{(e)}\} \cup \{\cB(f,1) \colon f \in \cF\} \cup \{ \cB(1,q) \colon q \in \cQ\}\]
is a family whose products generate the topology of $\cG_H$. 
\end{proof}

\section{Proof of the realisation theorem}
\label{sec:proof}

For $\varphi \in \Aut(H)$, define $\Phi_\varphi \in \Aut(\cG_H)$ by 
\[ \Phi_\varphi(\gamma, f,q) = (R_\varphi\gamma, f, \varphi q \varphi^{-1}), \]
where, in the second coordinate, both $\Aut(H)$ and $D_H$ are regarded as subgroups of $\Bij(H)$. Note that $\varphi \in \Aut(H)$ normalizes $D_H$ in the permutation group because 
\[ 
(\varphi (s,t) \varphi^{-1})i = \varphi (s\varphi^{-1}(i)t^{-1}) = \varphi(s) i \varphi(t)^{-1}
= (\varphi(s),\varphi(t))i
\] 
for $(s,t) \in H\times H$, and
\[ 
(\varphi \mff \varphi^{-1})i = i^{-1} = \mff i. 
\]

\begin{theorem} \label{thm:main}
 The map $\Aut(H)\to\Aut(\cG_H)$ given by $\varphi\mapsto \Phi_\varphi$ descends to an isomorphism $\Out(H)\cong \Out(\cG_H)$.
\end{theorem}
The proof of this theorem takes up the remainder of this section.

\subsection{Injectivity}

\begin{proposition} \label{prop:injection}
The map $\Aut(H)\to\Aut(\cG_H)$, $\varphi\mapsto \Phi_\varphi$ descends to an injection $\Out(H)\to \Out(\cG_H)$.
\end{proposition}
\begin{proof}
Fix $\varphi \in \Aut(H)$. 
It suffices to show that $\Phi_\varphi$ is inner if and only if $\varphi$ is inner. If $\varphi = \Ad_h$ for some $h \in H$, then $\Phi_\varphi = \Ad_{\cB(1,w)}$, where $w=(h,h)\in H\times H\subseteq D_H$, so that it is inner. Conversely, suppose $\Phi_\varphi = \Ad_\cB$ for some full  bisection $\cB \subseteq \cG_H$. 
Since the restriction of $\Phi_\varphi$ to the unit space is $R_\varphi^{(0)}$, we have $R_\varphi^{(0)} = \pi_\cB$ by assumption. 

By Lemma~\ref{lem:bisection}, choose a non-empty clopen set $O$ of the form 
\[ O = \prod_{i \in S} C_i \times \prod_{i \not\in S} \Zz_2 \subseteq s(\cB),\]
where $C_i \subseteq \Zz_2$ is a coset ($C_i := \Zz_2$ for $i \not\in S$), such that $\pi_\cB$ is of the form~\eqref{eqn:unit-map} on $O$ for some $(d_i, s_i) \in \Zz[1/2] \rtimes L_2$ for $i \in H$, $f \in \F$, and $q \in D_H$.  
Hence, we have 
\begin{equation} 
x_{\varphi^{-1}(i)} = s_if(x_{q^{-1}i}) + d_i \quad \quad (x \in O, i \in H). 
\end{equation}
Since $f \colon \Zz_2 \to \Zz_2$ is injective and  each $C_i$ contains at least two points, this implies that $\varphi^{-1}(i) = q^{-1}(i)$ for all $i \in H$. Hence, $\varphi = q$ in $\Bij(H)$. 
Now the claim follows by $\Aut(H) \cap D_H = \Inn(H)$ in $\Bij(H)$ since $H$ is noncommutative. 
\end{proof}

\subsection{Uniform convergence argument}
In this subsection, we show that $\Iso(\cE_H)$ is preserved under every automorphism of $\cG_H$, by characterising elements of $\Iso(\cE_H)$ in terms of a uniform convergence property of the unit maps of bisection neighbourhoods. 

\begin{lemma} \label{lem:convergent-returns}
    Let $\cB \subseteq \cG_H$ be a bisection and let $O \subseteq X$ be an open set. Suppose $O$ is of the form~\eqref{eqn:rest-prod} and $\pi_\cB$ is of the form~\eqref{eqn:unit-map} on $O$ for some finite set $S \subseteq H$, $(d_i, s_i) \in \Zz[1/2] \rtimes L_2$ for $i \in H$, $f \in \F$, and $q \in D_H$ from Lemma~\ref{lem:bisection}.
    If there exists a non-empty clopen set $U \subseteq O$ such that $\pi_\cB(U) \subseteq U$ and $\pi_\cB^n|_U$ converges uniformly to a continuous map, then $f=1$ and $q=1$. 
\end{lemma}
\begin{remark} \label{rmk:uniform}
    Since $U$ is compact, uniformity of convergence does not depend on the choice of metric. If $\ell := \lim_{n \to \infty} \pi_\cB^n|_U \colon U \to U$, then the uniformity is equivalent to the property that for every finite set $J \subseteq H$ and $m \geq 1$, there exists $N \in \Nz$ such that  
    \[ \pi_\cB^n(y)_i \equiv \ell(y)_i \pmod{2^m}\]
    for all $n \geq N$, $y \in U$, and $i \in J$. 
\end{remark}

\begin{proof}[Proof of Lemma~\ref{lem:convergent-returns}]
    Choose $R \subseteq U$ of the form 
    \[ R = \prod_{i \in A} C_i \times \prod_{i \not\in A} \Zz_2,\]
    where $A \subseteq H$ is a finite subset with $S \subseteq A$, $C_i \subseteq \Zz_2$ is a coset, and $C_i=\Zz_2$ for $i \not\in A$. 

    Suppose $q \neq 1$. We claim that there exists $ i \in H$ such that $qi \neq i$ and $q^{-n} i \not\in A$ for all $n \geq 0$. First, suppose $q$ has an infinite orbit in $H$. If the orbit of $i_0 \in H$ is infinite, then the action $q \colon \Zz \acts q^\Zz i_0$ is free, so that $q^ni_0 \not\in A$ for $n \in \Zz$ such that $|n|$ is sufficiently large.   
    Hence, we can choose $i \in H$ such that $qi \neq i$ and $q^{-n}i \not\in A$ for all $n \geq 0$. Next, suppose all orbits of $q$ in $H$ are finite. 
    By Lemma~\ref{lem:QI-infinite}, the number of $q$-orbits $C$ such that $|C| \geq 2$ is infinite. 
    In addition, the set 
    \[ \{ C \subseteq H \colon C \mbox{ is a $q$-orbit and } C \cap A \neq \emptyset\}\]
    is finite, because such a $C$ is a $q$-orbit of some $j \in A$. Hence, we can choose a $q$-orbit $C$ such that $|C| \geq 2$ and $C \cap A = \emptyset$. Then, any $i \in C$ has the desired property. Therefore, the claim holds. 

    Fix such an $i \in H$. By Equation~\eqref{eqn:unit-map} and the assumption $\pi_\cB(U) \subseteq U \subseteq O$, we have 
    \begin{equation} \label{eqn:convergent-return1}
        \pi_\cB^n(y)_i = f^n(y_{q^{-n}i})
        \qquad (y \in R,\ n \geq 0).
    \end{equation}
    By Remark~\ref{rmk:uniform},
    there exists $N \geq 1$ such that
    \begin{equation} \label{eqn:convergent-return2}
        \pi_\cB^n(y)_i \equiv \pi_\cB^{n+1}(y)_i \pmod{2}
        \qquad (y \in R,\ n \geq N).
    \end{equation}
    Fix $n \geq N$. By the choice of $i \in H$, we have $q^{-n}i \neq q^{-(n+1)}i$ and $q^{-n}i,\, q^{-(n+1)}i \not\in A$. 
    We can therefore choose $y \in R$ such that
    \[
        y_{q^{-n}i} = f^{-n}(0)
        \quad \mbox{and} \quad 
        y_{q^{-(n+1)}i} = f^{-(n+1)}(1).
    \]
    Equation~\eqref{eqn:convergent-return1} then gives
    \[
        \pi_\cB^n(y)_i = 0
        \quad \mbox{and} \quad 
        \pi_\cB^{n+1}(y)_i = 1,
    \]
    contradicting~\eqref{eqn:convergent-return2}.
    Hence, we conclude that $q=1$.

    Choose $j \in H \setminus A$. By Equation~\eqref{eqn:unit-map}, we have
    \[
        \pi_\cB^n(y)_j = f^n(y_j)
        \qquad (y \in R,\ n \geq 0).
    \]
    By using Remark~\ref{rmk:uniform}, we can see that $f^n$ converges uniformly on $\Zz_2$ to a continuous map. Lemma~\ref{lem:general-id} therefore gives $f=1$.
\end{proof}

\begin{proposition} \label{prop:intrinsic}
    The subgroupoid $\Iso(\cE_H) \subseteq \cG_H$ is generated by elements $\gamma \in \Iso(\cG_H)$ with the following property: there exists a compact open bisection $\cB \subseteq \cG_H$ such that $\gamma \in \cB$, $r(\cB) \subseteq s(\cB)$, and $\pi_\cB^n \colon s(\cB) \to s(\cB)$ uniformly converges to a continuous map on $s(\cB)$. In particular, we have 
    \[ \Phi(\Iso(\cE_H)) = \Iso(\cE_H)\]
    for every $\Phi \in \Aut(\cG_H)$. 
\end{proposition}
\begin{proof}
    For $i \in H$, let $F_i$ be the set of elements $g = (g_j)_{j \in H} \in \Iso(\cE_H)$ such that $g_j \in \Zz_2$ for $j \neq i$ and if $g_i=(b,s,z_0)$, then $|s|_2<1$, where $|\cdot|_2$ is the norm of $\Zz_2$. We first claim that $\bigsqcup_{i \in H} F_i$ generates $\Iso(\cE_H)$. 
    It is clear that any $g \in \Iso(\cE_H)$ is decomposed into a finite product of elements in $\Iso(\cE_H)$ with unique non-unit coordinates. Hence, 
    it suffices to show that $\Iso(\cK)$ is generated by 
    \[ F = \{(b,s,z_0) \in \Iso(\cK) \colon |s|_2<1\}. \]
    Let $\gamma=(b,s,z_0)\in\Iso(\cK)\setminus\Zz_2$.
    Then, $s\ne1$. If $|s|_2\ne1$, either $\gamma\in F$ or
    $\gamma^{-1}\in F$. Hence, we may assume $s=-1$.
    Then, $b=2z_0$, so that 
    $z_0=b/2\in\Zz[1/2]\cap\Zz_2=\Zz$. Let
    \[
        \tau=(-z_0,2,z_0) \in F.
    \]
    Then, we have
    \[
        \tau\gamma=(3z_0,-2,z_0)\in F,
    \]
    so that $\gamma=\tau^{-1}(\tau\gamma)$.
    Thus, $\Iso(\cK)$ is generated by $F$.

    We first show that every element of $F_i$ has the stated property. 
    Let $g = (g_j)_{j \in H} \in F_i$ and let $g_i = (b,s,z_0) \in \Iso(\cK)$ with $|s|_2<1$. 
    Define a bisection $\cB \subseteq \cE_H$ by 
    \[ \cB = \cU \times \prod_{j \neq i} \Zz_2, \]
    where $\cU \subseteq \cK$ is the bisection defined by 
    $\cU := \{ (b,s,z) \mid z \in \Zz_2\}$, which sits in the $i$-th coordinate.   
    Then, we have  
    \[ \pi_\cU(z) = sz + b \quad (z \in \Zz_2).\]
    It is clear that $r(\cB) \subseteq s(\cB)$. Since $|s|_2 < 1$ and
    \[ \pi_\cU^n(z) = z_0 + s^n(z-z_0)\quad (z \in s(\cU)), \]
    the sequence $\pi_\cU^n$ converges uniformly to the constant map $z \mapsto z_0$ on $s(\cU)$. 
    Hence, the sequence $\pi_\cB^n$ converges uniformly to $\pi_{i,z_0}$ on $s(\cB)$, where 
    \[ \pi_{i,z_0}(y)_j = \begin{cases}
        z_0 & (j=i) \\ y_j & (j \neq i).
    \end{cases}\]

    Next, we show the reverse inclusion. Let $\gamma \in \Iso(\cG_H)$, and $\cB \subseteq \cG_H$ be a compact open bisection such that 
    $\gamma \in \cB$, $r(\cB) \subseteq s(\cB)$, and  $\pi_\cB^n$ uniformly converges to a continuous map. It suffices to show $\gamma \in \Iso(\cE_H)$. 
    Let $x = s(\gamma)$. By the proof of Lemma~\ref{lem:bisection}, choose a compact open neighbourhood $O \subseteq X$ of $x$ such that $O$ is of the form \eqref{eqn:rest-prod} and $\pi_\cB$ is of the form \eqref{eqn:unit-map} on $O$. By Lemma~\ref{lem:invariant-clopen}, choose a clopen neighbourhood $U \subseteq O$ of $x$ such that $\pi_\cB(U) \subseteq U$. Hence, by Lemma~\ref{lem:convergent-returns}, we have $\gamma \in \Iso(\cE_H)$.   

    Finally, since $\Iso(\cE_H)$ is characterized entirely in terms of the topological groupoid structure of $\cG_H$, it is preserved by every automorphism of $\cG_H$.
\end{proof}

\subsection{Arguments with cocycles}

Let $\omega \colon \cG_H \to \F \times D_H$ be the canonical cocycle associated with the semidirect product. In this subsection, we analyse the cocycle $\omega \circ \Phi$, where $\Phi \in \Aut(\cG_H)$ is a given automorphism. We show that, after composing $\Phi$ with an inner automorphism, the resulting cocycle becomes trivial up to an automorphism of $\F \times D_H$ (see Proposition~\ref{prop:recovery-uptoinner}).

We first establish a partial rigidity result for cocycles on $\cG_H$, which is based on Theorem~\ref{thm:superrigidity}. 
\begin{lemma} \label{lem:finite-alphabet}
    Let $T$ be a discrete group. 
    For any continuous cocycle $c \colon \cG_H \to T$, there are a continuous map $b \colon X \to T$ and a homomorphism $\eta \colon H\times H \to T$ with 
    \[ b(px) c(px,p)b(x)^{-1} = \eta(p) \quad (p \in H\times H, x \in X). \]
\end{lemma}
\begin{proof}
    Fix a finite symmetric generating set $S_{H\times H}$ of $H\times H$. For $s \in S_{H\times H}$, define $c_s \colon X \to T$ by $c_s(x) := c(sx,s)$ for $x \in X$. Since $S_{H\times H}$ is finite and $c_s$ is locally constant for any $s \in S_{H\times H}$, we can choose $N \geq 1$ such that all $c_s$ factor through $\pi_N \colon X \to X_N = (\Zz/2^N\Zz)^H$. Note that $\pi_N$ is $H\times H$-equivariant because $H\times H$ only permutes coordinates. Then, we can write $c_s = \bar{c}_s\pi_N$ for a unique continuous map $\bar{c}_s\colon X_N\to T$. 

    Let $p \in H\times H$ and write $p=s_1 \dots s_k$ for some $s_i \in S_{H\times H}$. By the cocycle identity, we have 
    \[ c(px,p) = \prod_{j=1}^k \bar{c}_{s_j}(s_{j+1}\dots s_k\pi_N(x)), \]
    where the product is ordered from $j=1$ to $k$. Define a map $\bar{c} \colon X_N \rtimes (H \times H) \to T$ by
    \[ \bar{c}(pz,p) := \prod_{j=1}^k \bar{c}_{s_j}(s_{j+1}\dots s_kz)
    \quad (z \in X_N). \]
    The function $\bar{c}$ is continuous and does not depend on the choice of the decomposition of $p$. Indeed, since $\pi_N$ is surjective, we have $\bar{c}(pz,p) = c(px,p)$, where $x$ is a preimage of $z$, and the right hand side does not depend on the decomposition. By the $H\times H$-equivariance of $\pi_N$, $\bar{c}$ satisfies the cocycle identity: 
    \[ \bar{c}(pp'z,pp') = \bar{c}(pp'z,p)\bar{c}(p'z,p'). \quad (z \in X_N). \]

    By Theorem~\ref{thm:superrigidity}, there is a continuous map $\bar{b} \colon X_N \to T$ and a group homomorphism $\eta \colon H\times H \to T$ such that 
    \[ \bar{b}(pz)\bar{c}(pz,p)\bar{b}(z)^{-1} = \eta(p) \quad (p \in H\times H, z \in X_N). \]
    Now the claim follows by the $H\times H$-equivariance of $\pi_N$. 
\end{proof}

\begin{lemma} \label{lem:diagonal-directions}
    Let $c \colon \cG_H \to \F\times D_H$ be a cocycle. Suppose $c(\Iso(\cE_H))=1$ and $c(px,p)=\eta(p)$ for $p \in H \times H$, where $\eta \colon H\times H \to \F\times D_H$ is a homomorphism. Then, $c(\cE_H)=1$. 
\end{lemma}
\begin{proof}
    For $i \in H$, $\gamma \in \cK$, and $z \in \Zz_2^{H \setminus \{i\}}$, define $\iota_{i,z}(\gamma) \in \cE_H$ by  
    \[ \iota_{i,z}(\gamma)_j = \begin{cases}
        \gamma & (j=i) \\ z_j & (j \neq i).
    \end{cases}\]
    Fix $i \in H$ and $\gamma \in \cK$, and define 
    $a \colon \Zz_2^{H \setminus \{i\}} \to \F \times D_H$ by 
    $a(z)=c(\iota_{i,z}(\gamma))$. By compactness of $X$, the image $W' \subseteq \F\times D_H$ of $a$ is a finite set. For $p \in (H\times H)_i$, we have 
    \begin{align*}
    \eta(p)a(z)\eta(p)^{-1}
    &= c\Bigl(
        \bigl(p\,\r(\iota_{i,z}(\gamma)),p\bigr)\,
        \iota_{i,z}(\gamma)\,
        \bigl(p\,\s(\iota_{i,z}(\gamma)),p\bigr)^{-1}
       \Bigr) \\
    &= c(\iota_{pi,pz}(\gamma))
     = c(\iota_{i,pz}(\gamma))
     = a(pz).
    \end{align*}
    Hence, the map $\Zz_2^{H\setminus\{i\}} \to W',\, z \mapsto a(z)$ is $(H\times H)_i$-equivariant with respect to the action $(H\times H)_i \acts W'$ by $\Ad_{\eta(p)}$. By Lemma~\ref{lem:general-absence} and Lemma~\ref{lem:mixing}, $W'$ is a singleton. 
    
    For $i \in H$, define $c_i \colon \cK \to \F\times D_H$ by 
    $c_i(\gamma) = c(\iota_{i,z}(\gamma))$, 
    which is independent of the choice of $z \in \Zz_2^{H \setminus \{i\}}$. We can directly see that $c_i$ is a continuous cocycle. 
    If $\gamma \in \Iso(\cK)$, then $\iota_{i,z}(\gamma) \in \Iso(\cE_H)$, so that $c_i(\gamma)=1$.  

    For $f \in \F$, define $T_f \colon X \to \F\times D_H$ by $T_f(x) :=c(fx,f)$ for $x \in X$. Since $\F$ commutes with $H\times H$ in $\F\times D_H$ by definition, we have 
    \[ T_f(px) = \eta(p)T_f(x)\eta(p)^{-1}\]
    for $p \in H \times H$ and $x \in X$. 
    Similarly, since the image of $T_f$ is finite, we can apply Lemma~\ref{lem:general-absence} and Lemma~\ref{lem:mixing} to $T_f$, so that it is constant. Let $t_f \in \F\times D_H$ be the image of $T_f$. 
    We denote by $\cU_f$ the corresponding full bisection of $f \in \F$. We have 
    \begin{align}
         c_i\bigl(\Ad_{\cU_f}(\gamma)\bigr) 
         &= c\bigl(\iota_{i,f(z)}(\Ad_{\cU_f}(\gamma))\bigr)\notag\\
         &= c(f\r(\iota_{i,z}(\gamma)), f)c(\iota_{i,z}(\gamma))c(f\s(\iota_{i,z}(\gamma)),f)^{-1}\notag\\
         &= t_fc_i(\gamma)t_f^{-1}. \label{eq:short-67-equivariance}
    \end{align}
    
    Fix $i \in H$. Since $(0,2,0) \in \Iso(\cK)$ and $c_i$ is continuous, we can choose an open neighbourhood $V \subseteq \Zz_2$ of $0$ such that
    \[
       c_i(0,2,z)=1
       \qquad(z\in V).
    \]
    Let $\gamma \in \cK \setminus \Iso(\cK)$, and let $x=\s(\gamma)$, $y=\r(\gamma)$. 
    By minimality of $\cK$, choose $z\in V\cap\cK x$ such that $x,y,z,2z$ are pairwise distinct. Then, $x,y,z,2z$ lie in a single $\F$-orbit. By \cite[Lemma~6.10]{GV26}, we can choose $f\in\F$ such that
    \[
        f(x)=z,\qquad f(y)=2z.
    \]
    Both $\Ad_{\cU_f}(\gamma)$ and $\delta=(0,2,z)$ have source $z$ and range $2z$. Therefore, we have $\delta^{-1}\Ad_{\cU_f}(\gamma) \in \Iso(\cK)$, and Equation~\eqref{eq:short-67-equivariance} gives
    \[
      1
      =c_i(\delta^{-1}\Ad_{\cU_f}(\gamma))
      =c_i(\delta)^{-1}c_i(\Ad_{\cU_f}(\gamma))
      =t_f c_i(\gamma)t_f^{-1}.
    \]
    Hence, we conclude that  $c_i(\gamma)=1$ for all $\gamma \in \cK$. 
    Now we have $c(\cE_H)=1$ because $\cE_H$ is generated by 
    elements of the form $\iota_{i,z}(\gamma)$. 
\end{proof}

The following lemma will be used to relate the cohomology relation on cocycles to equality of automorphisms modulo inner automorphisms, which is made possible by the vanishing of the 0-th homology of $\cE_H$:
\begin{lemma}\label{lem:full-bisections}
    For any non-empty compact open subsets $U,V \subseteq X$, there exists a compact open bisection $\cB \subseteq \cE_H$ such that $s(\cB)=U$ and $r(\cB)=V$. Moreover, for any continuous map $d\colon X \to \F\times D_H$, there exists a compact open full bisection $\cB \subseteq \cG_H$ such that 
        \[ d = \omega \circ (s|_\cB)^{-1}. \]
\end{lemma}
\begin{proof}
    By Proposition~\ref{prop:BKT}, $\H_0(\cK)=0$. The first claim follows from cancellation of $\cE_H$ \cite[Theorem~4.2(3)]{Mat16} and $\H_0(\cE_H)=0$, which follows from K\"unneth formula \cite[Theorem~2.4]{Mat16} and continuity of $\H_0$ with respect to the direct limits \cite[Proposition 4.7]{FKPS19}.  

    For the latter claim, let $X = U_1 \sqcup \dots \sqcup U_k$ be the decomposition such that $d(U_i)=\{w_i\}$ for some $w_i \in \F\times D_H$. Let $X=V_1\sqcup \dots \sqcup V_k$ be a decomposition with a non-empty clopen $V_i \subseteq X$. By the first claim, choose a bisection $\cB_i \subseteq \cE_H$ such that $s(\cB_i)=w_iU_i$ and $r(\cB_i)=V_i$. Let $\cL_i := w_iU_i \times \{w_i\} \subseteq \cG_H$, so that $\s(\cL_i)=U_i$ and $\r(\cL_i)=w_iU_i$. Let 
    \[ \cB = \bigsqcup_{i=1}^k \cB_i\cL_i. \]
    Then, $s(\cB_i\cL_i) = U_i$, $r(\cB_i\cL_i)=V_i$, and $\omega(\cB_i\cL_i)=\{w_i\}$. Therefore, $\cB$ is full and $d= \omega \circ (s|_\cB)^{-1}$. 
\end{proof}

\begin{proposition}\label{prop:recovery-uptoinner}
    For every $\Phi \in \Aut(\cG_H)$, there exist a compact open full bisection $\cB \subseteq \cG_H$ and $\alpha \in \Aut(\F\times D_H)$ such that 
    \[ \omega \circ \Ad_\cB \circ \Phi = \alpha \circ \omega,\quad (\Ad_\cB \circ \Phi)(\cE_H) = \cE_H.\]
\end{proposition}
\begin{proof}
    Put $c_0= \omega \circ \Phi$. By Proposition~\ref{prop:intrinsic}, $c_0$ is trivial on $\Iso(\cE_H)$. By Lemma~\ref{lem:finite-alphabet}, we can take a continuous map $b \colon X \to \F\times D_H$ and a homomorphism $\eta \colon H\times H \to \F\times D_H$ such that 
    \[ \eta(p) = b(px)c_0(px,p)b(x)^{-1} \quad (p \in H\times H, x \in X). \]
    Define a cocycle $c \colon \cG_H \to \F\times D_H$ by 
    \[ c(\gamma) = b(r(\gamma))c_0(\gamma)b(s(\gamma))^{-1}, \]
    so that $c(px,p) = \eta(p)$ for $p \in H\times H$ and $x \in X$. Then, $c$ is still trivial on $\Iso(\cE_H)$. Indeed, if $\gamma \in \Iso(\cE_H)$ and $s(\gamma)=r(\gamma)=x$, then $c(\gamma)=b(x)c_0(\gamma)b(x)^{-1}=1$. By Lemma~\ref{lem:diagonal-directions}, we have $c(\cE_H)=1$. 

    Let $h=\Phi^0$, and we apply Lemma~\ref{lem:full-bisections} to $b \circ h^{-1} \colon X \to \F\times D_H$, so that we obtain a compact open full bisection $\cB \subseteq \cG_H$ such that $b \circ h^{-1} = \omega \circ (s|_\cB)^{-1}$. Put $\Psi = \Ad_\cB \circ \Phi$. Then, for $\gamma \in \cG_H$, we have 
    \begin{align*}
        (\omega \circ \Psi)(\gamma) 
        &=\omega((s|_\cB)^{-1}\circ r\circ\Phi(\gamma))\omega(\Phi(\gamma))
          \omega(((s|_\cB)^{-1}\circ s \circ \Phi(\gamma))^{-1}) \\
        &=\omega((s|_\cB)^{-1}\circ h \circ r (\gamma))\omega(\Phi(\gamma))
          \omega((s|_\cB)^{-1}\circ h \circ s (\gamma))^{-1} \\
        &=b(r(\gamma))c_0(\gamma)b(s(\gamma))^{-1} = c(\gamma).
    \end{align*}

    Next, we claim that $c(\gamma,w)=c(\delta,w)$ for all $w \in \F\times D_H$ and $\gamma,\delta \in \cE_H$. 
    First, if $\s(\gamma)=\s(\delta)$ or $\r(\gamma)=\r(\delta)$, then we have $(\gamma,w)(\delta,w)^{-1} \in \cE_H$ or $(\gamma,w)^{-1}(\delta,w) \in \cE_H$, so that $c(\gamma,w)=c(\delta,w)$ by $c(\cE_H)=1$. In particular, $c(\gamma,w)=c(\s(\gamma),w) = c(\r(\gamma),w)$. 
    Now the claim holds for general $\gamma,\delta \in \cE_H$ since $c(-,w)$ is locally constant on $X$ and $\cE_H$ is minimal. 

    Hence, the map $\alpha \colon \F\times D_H \to \F\times D_H$ defined by  
        \[ \alpha(w) := c(wx,w)\quad (w \in \F\times D_H)\]
    does not depend on the choice of $x \in X$. We have 
    \[ \alpha(ww') = c(ww'x,ww') = c(ww'x,w)c(w'x,w')=\alpha(w)\alpha(w')\]
    for $w,w' \in \F\times D_H$, so that $\alpha$ is a group homomorphism. In addition, we have $c=\alpha \circ \omega$ because $c(\gamma,w)=c(\delta,w)$ for all $\gamma,\delta \in \cE_H$. 
    Consequently, we have $\omega \circ \Psi = \alpha \circ \omega$. 

    We show $\alpha \in \Aut(\F\times D_H)$. Since 
    \[\alpha(\F\times D_H) = \alpha \circ \omega(\cG_H) = \omega \circ \Psi(\cG_H) = \omega(\cG_H) = \F\times D_H, \]
    $\alpha$ is surjective. Suppose $\Ker\, \alpha \neq 1$. By Lemma~\ref{lem:normal-subgroups}, there is $w \in (\Ker\, \alpha) \setminus \{1\}$ and $x \in X$ such that $wx=x$. Then, $\gamma := (x,w) \in \Iso(\cG_H)$ satisfies $\omega(\gamma)=w \neq 1$ and $\omega \circ\Psi(\gamma)=\alpha(w) =1$. 
    The former equality implies that $\gamma \not\in \cE_H \cap \Iso(\cG_H) = \Iso(\cE_H)$ and
    the latter equality implies that $\Psi(\gamma) \in \cE_H \cap \Iso(\cG_H)=\Iso(\cE_H)$. 
    This contradicts Proposition~\ref{prop:intrinsic}. Therefore, $\alpha$ is bijective. 

    Finally, we have 
    \[ \Psi^{-1}(\cE_H) = \Ker (\omega \circ \Psi)=\Ker (\alpha \circ \omega) = \Ker\, \omega = \cE_H\]
    by injectivity of $\alpha$, which completes the proof. 
\end{proof}

\subsection{Arguments with permutations} \label{ssec:permutation}
In this subsection, we show that, up to composition with an inner automorphism, every automorphism is induced by a permutation of the factors of the restricted product. We first establish this description on all but finitely many factors (Proposition~\ref{prop:cofinite-coordinate-recovery}) and then deal with the remaining ones (Proposition~\ref{prop:finite-coordinate}).

\begin{lemma} \label{lem:|A|=|B|}
    For a finite subset $A \subseteq H$, let 
    \[ \cL_A = \cK^A \times \Zz_2^{H \setminus A}. \]
    Let $A,B \subseteq H$ be finite subsets, $\Phi \in \Aut(\cE_H)$, and $h=\Phi^0$. Suppose $h$ is of the form 
    \[ h(x,z) =(h_z(x),r_\kappa(z)) \qquad (x \in \Zz_2^A, z \in \Zz_2^{H\setminus A}) \]
    for some continuous maps $h_z \colon \Zz_2^A \to \Zz_2^B$ for each $z \in \Zz_2^{H \setminus A}$ and a bijection $\kappa \colon H \setminus B \to H \setminus A$, where 
    \[
    r_\kappa:\Zz_2^{H\setminus A}\longrightarrow \Zz_2^{H\setminus B},
    \qquad
    r_\kappa(z)_j=z_{\kappa(j)}.
    \]
    Then, we have $\Phi(\cL_A)=\cL_B$ and $|A|=|B|$. 
\end{lemma}
\begin{proof}
    Note that $h_z$ is automatically a homeomorphism for each $z \in \Zz_2^{H\setminus A}$. 
    We regard every $\cL_A$ as an open subgroupoid of $\cE_H$. 
    We show that $\Phi(\cL_A) \subseteq \cL_B$. 
    Let $\gamma \in \cL_A$ and let $\cB$ be a compact open bisection of $\cL_A$ containing $\gamma$. Then, the unit map $\pi_\cB$ of $\cB$ satisfies 
    \[ \pi_\cB(y)_j=y_j \qquad (y \in s(\cB), j\not\in A).\]
    Moreover, since $\pi_{\Phi(\cB)}= h\pi_\cB h^{-1}$, we have 
    \[ \pi_{\Phi(\cB)}(h(y))_j = 
    h(\pi_\cB(y))_j
    =\pi_\cB(y)_{\kappa(j)}
    =y_{\kappa(j)} = h(y)_j \]
    for $y \in s(\cB), j\not\in B$. 
    Hence, we have 
    \[ \pi_{\Phi(\cB)}(x)_j = x_j \qquad (x \in h(s(\cB)), j \not\in B). \]
    By choosing $\cB$ small enough, we may assume that for all $j \in H$, 
    \[ \pi_{\Phi(\cB)}(x)_j = s_j x_j + d_j \qquad (x \in h(s(\cB)))\]
    for some $s_j \in L_2$ and $d_j \in \Zz[1/2]$. Hence, for $j \not\in B$, we have 
    \[ s_j x_j + d_j = x_j \qquad (x \in h(s(\cB))), \]
    which implies $s_j=1$ and $d_j=0$ for all $j \not\in B$. Therefore, $\Phi(\gamma)_j \in \Zz_2$ for $j \not\in B$, so that $\Phi(\cL_A) \subseteq \cL_B$. Applying the same argument to $\Phi^{-1}$, we obtain the reverse inclusion, so that $\Phi(\cL_A) = \cL_B$.  

    Finally, in order to show $|A|=|B|$, it suffices to show that $\cK^n \cong \cK^m$ implies $n=m$. First, for each $x \in \Qz \cap \Zz_2$, the isotropy group $(\cK)_x^x$ is isomorphic to either $\Zz$ or $\Zz \times \Zz/2\Zz$ by Lemma~\ref{lem:isotropy}. 
    In both cases, we have $\rank (\cK)_x^x = 1$, where $\rank$ denotes the rank as an abelian group. Therefore, 
    \[ \max_{x \in \Zz_2^n} \rank(\cK^n)_x^x = n, \]
    so that we recover $n$ as an invariant. 
\end{proof}

\begin{proposition}\label{prop:cofinite-coordinate-recovery}
Suppose that $\Psi\in\Aut(\cG_H)$ satisfies
\[
\Psi(\cE_H)=\cE_H,
\qquad
\omega\circ\Psi=\alpha\circ\omega
\]
for some $\alpha\in\Aut(\F\times D_H)$.
Then, there exist $k\in\F$, finite subsets $A,S\subseteq H$ with $|A|=|S|$, a bijection
$\kappa \colon H\setminus S\longrightarrow H\setminus A$, and 
a family of homeomorphisms $h_z \colon \Zz_2^A \to \Zz_2^S$ for every $z \in \Zz_2^{H \setminus A}$ 
such that 
$h_z$ is the unit map of a groupoid isomorphism $\cK^A\longrightarrow\cK^S$, and 
\[ \bigl(\Ad_{\cB(k,1)} \circ \Psi\bigr)^0(u,z) = \bigl(h_z(u),r_\kappa(z)\bigr)
\qquad
(u\in \Zz_2^A,\ z\in \Zz_2^{H\setminus A}),\]
where 
\[
r_\kappa:\Zz_2^{H\setminus A}\longrightarrow \Zz_2^{H\setminus S},
\qquad
r_\kappa(z)_j=z_{\kappa(j)}.
\]
\end{proposition}
\begin{proof}
    By Lemma~\ref{lem:characteristic-factors}, $\alpha$ restricts to an automorphism $\beta \in \Aut(\F)$. Since $\Out(\F) \cong \Out(\cK)=1$ by Proposition~\ref{prop:outer-groups} and Proposition~\ref{prop:outer}, we can choose $k \in \F$ such that $\beta(f)= \Ad_k(f)=kfk^{-1}$ for all $f \in \F$. We have 
    \[ \omega \circ \Ad_{\cB(k^{-1},1)} \circ \Psi = \Ad_{(k,1)^{-1}} \circ \alpha \circ \omega. \]
    Hence, by replacing $\Psi$ with $\Ad_{\cB(k^{-1},1)} \circ \Psi$ and $\alpha$ with $\Ad_{(k,1)^{-1}}$, we may assume $\beta=\id$. Put $h = \Psi^0$. 

    By Proposition~\ref{prop:F-fg}, fix a finite symmetric generating set $F_0$ of $\F$. Fix $f \in F_0$.  
    Since 
    \[ \omega \circ \Psi(\cB(f,1)) = \alpha \circ \omega(\cB(f,1)) = \alpha(f,1) = (f,1) \]
    by assumption, we have $\Psi(\cB(f,1)) \subseteq \cE_H \times \{(f,1)\}$. 
    Hence, $\Psi(\cB(f,1))$ is of the form 
    \[ \Psi(\cB(f,1)) = \left( \tilde{\cB} \times \prod_{i \not\in S_f} \Zz_2 \right) \times \{(f,1)\}, \]
    where $S_f \subseteq H$ is a finite subset and $\tilde{\cB} \subseteq \cK^{S_f}$ is a full bisection. 
    We have 
    \[ \pi_{\Psi(\cB(f,1))} = h \pi_{\cB(f,1)} h^{-1} = hfh^{-1}. \]
    Hence, we have 
    \begin{equation} \label{eqn:cofinite}
        h(f(x))_j=(fh(x))_j \qquad (x \in X)
    \end{equation} 
    for $j \not\in S_f$. Let $S := \bigcup_{f \in F_0} S_f$. 
    Equation~\eqref{eqn:cofinite} holds for all $f \in \F$ and $j \not\in S$, since $F_0$ generates $\F$. 

    Let $j \not\in S$ and $h_j:= \pi_j \circ h$, where $\pi_j \colon X \to \Zz_2$ is the projection to the $j$-th coordinate. Since $h_j$ is $\F$-equivariant by Equation~\eqref{eqn:cofinite}, 
    $h_j(x) = x_{\kappa(j)}$ for some $\kappa(j) \in H$ by Lemma~\ref{lem:continuous-operations}, so that we obtain a map $\kappa \colon H \setminus S \to H$. If $\kappa$ is not injective and $\kappa(j)=\kappa(j')$ for some $j \neq j'$, then $y_j =y_{j'}$ for all $y \in h(X)$, which contradicts surjectivity of $h$. Hence, $\kappa$ is injective. 

    Let $B = \kappa(H \setminus S)$ and $A = H \setminus B$. We claim that $A$ is finite. We apply the above argument to $\Psi^{-1}$, so that we obtain a finite subset $T \subseteq H$ and an injection $\lambda \colon H \setminus T \to H$ such that $h^{-1}(y)_j = y_{\lambda(j)}$ for $y \in X$ and $j \not\in T$. If $j \in A \setminus T$ and $\lambda(j) \not\in S$, then 
    \[ x_j = h^{-1}(h(x))_j = h(x)_{\lambda(j)} = x_{\kappa(\lambda (j))} \qquad (x \in X), \]
    so that $j = \kappa(\lambda(j)) \in B$ since $\lambda(j) \not\in S$, which contradicts the assumption $j \in A \subseteq H \setminus B$. Hence, $A \subseteq T \cup \lambda^{-1}(S)$, which implies that $A$ is finite because $\lambda$ is injective. 

    Define a homeomorphism 
    \[ r_\kappa \colon \Zz_2^B \to \Zz_2^{H \setminus S},\qquad (r_\kappa (z))_j = z_{\kappa(j)}. \]
    For $z \in \Zz_2^B$, define $h_z \colon \Zz_2^A \to \Zz_2^S$ by 
    \begin{equation} \label{eqn:cofinite2}
        h(x,z) = (h_z(x), r_\kappa(z)) \qquad (x \in \Zz_2^A).
    \end{equation}
    This is well-defined since $h(x)_j = x_{\kappa(j)}$ for $x \in X$ and $j \not\in S$. 
    We have $h\bigl(\Zz_2^A \times \{ z\}\bigr) = \Zz_2^S \times \{r_\kappa(z)\}$,  
    so that $h_z$ is a homeomorphism.  

    Let 
    \[ \cL_A = \cK^A \times \Zz_2^B,\quad \cL_S = \cK^S \times \Zz_2^{H \setminus S} \]
    as in Lemma~\ref{lem:|A|=|B|}. Then, we have $\Psi(\cL_A)=\cL_S$ and $|A|=|S|$. 
    Fix $z \in \Zz_2^{B}$. Then, by the formula~\eqref{eqn:cofinite2}, we obtain
    \[ \Psi\bigl(\cK^A \times \{z\}\bigr) = \cK^S \times \{r_\kappa(z)\}. \]
    Hence, $h_z$ is the restriction of the isomorphism above. 
\end{proof}

Fix a non-empty compact zero-dimensional Hausdorff space $Z$. For $n \geq 1$, let $\cK_{n,Z} := \cK^n \times Z$, where the product is the direct product of groupoids.

\begin{lemma} \label{lem:rigidity}
    Let $\Phi \in \Aut(\cK_{n,Z})$ and let $h=\Phi^{0}$. Suppose $h$ is of the form $h(x,z)=(h_z(x),z)$ for $x \in \Zz_2^n$ and $z \in Z$, where $h_z \colon \Zz_2^n \to \Zz_2^n$ is a map. Then, there exist a clopen partition $Z = \bigsqcup_{l=1}^m C_l$, 
    a compact open full bisection $\cB_l \subseteq \cK^n$ and
    $\sigma_l \in \Sym(n)$ for each $l=1,\dots,m$ such that 
    \[ \Phi(\gamma,z) = (\Ad_{\cB_l} \circ R_{\sigma_l}(\gamma), z) \qquad (\gamma \in \cK^n, z \in C_l). 
    \]    
\end{lemma}
\begin{proof}
By Proposition~\ref{prop:K-properties} and Lemma~\ref{lem:locally-const}, there are a finite clopen
partition $Z=\bigsqcup_{l=1}^m C_l$ and automorphisms
$\Phi_l\in\Aut(\cK^n)$ for each $l=1,\dots,m$ such that
\[
  \Phi(\gamma,z)=(\Phi_l(\gamma),z)\quad (\gamma\in\cK^n, z\in C_l).
\]
Fix $l$ and $z\in C_l$. We regard $L_2^n$ as a group of
diagonal matrices.

For $x \in \Zz_2^n$, Lemma~\ref{lem:isotropy} implies that $x \in \Zz^n$ if and only if $(\cK^n)_x^x \cong (\Zz/2\Zz \times \Zz)^n$. Hence, we have $h_z(\Zz^n)=\Zz^n$. 
After composing $\Phi_l$ with the inner automorphism induced by translation by $-h_z(0) \in \Zz^n$, we may therefore assume $h_z(0)=0$.

The groupoid $\cK^n\cong (\Zz[1/2]^n\rtimes L_2^n)\ltimes\Zz_2^n$ is canonically identified with the algebraic action groupoid from Definition~\ref{def:BruceLi-groupoid} for the algebraic action $\{\pm2^k:k\geq0\}^n\acts\Zz^n$. We apply Theorem~\ref{thm:BruceLi-rigidity} to the cocycle $c$ given by composition of $\Phi_l$ with the canonical projection to $\Zz[1/2]^n\rtimes L_2^n$. This gives us $N\geq 1$ and an injective homomorphism $\beta \colon 2^N\Zz^n\to \Zz[1/2]^n$ such that 
\begin{equation}
\label{eqn:cocycle}
c((b,1),x)=(\beta(b),1) \quad \text{ for all } b\in 2^N\Zz^n, x\in 2^N\Zz_2^n.
\end{equation}
Moreover, Theorem~\ref{thm:BruceLi-rigidity} says that there is an injective homomorphism $\alpha\colon L_2^n\hookrightarrow L_2^n$ such that $\beta(s.x)=\alpha(s).\beta(x)$ for all $s\in \{\pm2^k:k\geq0\}^n$ and $x\in 2^N\Zz^n$.
The unique extension of $\beta$ to an automorphism of $\Qz^n$ is represented by a matrix $A\in\GL_n(\Qz)$, and the equivariance condition implies that $A$ satisfies $AL_2^nA^{-1}\subseteq L_2^n$.
By \eqref{eqn:cocycle}, we have 
\[ \Phi_l((x,1),0) = ((\beta(x),1),0) \qquad (x \in 2^N \Zz^N)\]
since $h_z(0)=0$. By comparing ranges, we have $h_z(x) = Ax$ for $x \in 2^N\Zz^n$, and hence the same equation holds for $x \in 2^N\Zz_2^n$ by continuity. 

Since $AL_2^nA^{-1}\subseteq L_2^n$, the matrix $B=A\operatorname{diag}(2,2^2,\ldots,2^n)A^{-1}$ is diagonal, and all eigenvalues are distinct, so that their eigenvectors are scalar multiples of $e_i$'s. For each $i=1,\dots,n$, since
\[ BAe_i = A\operatorname{diag}(2,2^2,\ldots,2^n) e_i = 2^iAe_i, \]
we see that $Ae_i$ is an eigenvector, so that there is $\sigma(i) \in \{1,\dots,n\}$ and $s_i \in \Qz$ with 
$Ae_i = s_i e_{\sigma(i)}$. We see that $\sigma$ defines an element of $\Sym(n)$. 

For each $i$, we have 
\[ h_z(2^Ne_i) = A(2^Ne_i) = 2^Ns_ie_{\sigma(i)} \in \Zz^n\]
for large $N$, which implies that $s_i \in \Zz[1/2]$. Applying the same argument to $\Phi^{-1}$, we also obtain $s_i^{-1} \in \Zz[1/2]$, so that $s_i \in L_2$. Hence, 
\[ h_z\circ (R_\sigma^{-1})^0(x) = \operatorname{diag}(s_{\sigma^{-1}(1)},\dots,s_{\sigma^{-1}(n)})x \]
on a neighbourhood of $0$. 
Therefore, $\Phi_l \circ R_{\sigma_l}^{-1}$ is inner with $\sigma_l:=\sigma$ by Lemma~\ref{lem:inner}. 
\end{proof}

\begin{proposition}
\label{prop:finite-coordinate}
    Let $J \subseteq H$ be a finite subset, 
    $\Phi \in \Aut(\cE_H)$, and 
    $h = \Phi^0$. 
    Suppose $h$ is of the form $h(x,z)=(h_z(x),z)$ for $x \in \Zz_2^J$ and $z \in \Zz_2^{H \setminus J}$, where $h_z \colon \Zz_2^J \to \Zz_2^J$ is a map. Then, there exist a compact open full bisection $\cB \subseteq \cE_H$ and $\sigma \in \Sym(J)$ such that $\Phi = \Ad_{\cB} \circ R_\sigma$. Here, we canonically identify $\Sym(J) \subseteq \Sym(H)$.
\end{proposition} 

\begin{proof}
    If $J=\emptyset$, then $h=\id$, so the claim is obvious. 
    Suppose $J \neq \emptyset$ and let $n=|J|$, $Z=\Zz_2^{H \setminus J}$. 
    By Lemma~\ref{lem:|A|=|B|} applied to $A=B=J$ and $\kappa=\id$, we have $\Phi(\cK_{n,Z})=\cK_{n,Z}$. Hence, by Lemma~\ref{lem:rigidity}, we can choose a clopen partition $Z = \bigsqcup_{l=1}^m C_l$, a compact open full bisection $\cB_l \subseteq \cK^J$ and $\sigma_l \in \Sym(J)$ for each $l=1,\dots,m$ such that 
    \[ \Phi(\gamma,z) = (\Ad_{\cB_l} \circ R_{\sigma_l}(\gamma), z) \qquad (\gamma \in \cK^J, z \in C_l). \]

    We show that $\sigma_l$ does not depend on $l$. 
    For each $l$, let $\tilde{\cB}_l := \cB_l \times \Zz_2^{H \setminus J} \subseteq \cE_H$ and regard it as a bisection. 
    Let $\gamma \in \cE_H$ with $s(\gamma)=x$, $r(\gamma)=x'$. 
    Choose a compact open product bisection $\cU \subseteq \cE_H$ containing $\gamma$. 
    By choosing $\cU$ small enough, we may assume that $\pr_{H\setminus J}(s(\cU)) \subseteq C_l$ and $\pr_{H\setminus J}(r(\cU)) \subseteq C_{l'}$ for some $l,l' \in \{1,\dots,m\}$, where $\pr_{H \setminus J} \colon \Zz_2^H \to \Zz_2^{H \setminus J}$ is the projection. 
    Under the identification $\Sym(J) \subseteq \Sym(H)$, 
    the unit map of $\Phi^{-1}(\cU)$ is given by
    \[ \pi_{\Phi^{-1}(\cU)} = h^{-1} \circ \pi_{\cU} \circ h
       = (R^0_{\sigma_{l'}})^{-1} \circ \pi_{\tilde \cB_{l'}^{-1}} \pi_{\cU} \pi_{\tilde \cB_{l}} \circ R^0_{\sigma_l}. 
    \]
    Let $\cV = \tilde\cB_{l'}^{-1} \cU \tilde\cB_l$. By replacing $\cU$ by a smaller one, we may assume that $\cV$ is of the form 
    \[
        \cV=\prod_{i\in H}\cV_i \subseteq \cE_H
    \]
    with $\cV_i=\Zz_2$ for all but finitely many $i$. 
    For $y \in h^{-1}(s(\cU))$ and $j \in H$, we have
    \begin{align*}
        \pi_{\Phi^{-1}(\cU)}(y)_j &= (( R_{\sigma_{l'}}^0)^{-1} \circ \pi_{\cV} \circ R^0_{\sigma_l} (y))_j \\
        &= (\pi_{\cV} \circ R_{\sigma_l}^0 (y))_{\sigma_{l'}(j)} \\
        &= \pi_{\cV_{\sigma_{l'}(j)}}(y_{\sigma_l^{-1}\sigma_{l'}(j)}). 
    \end{align*}
    Hence, $\sigma_{l'}^{-1}\sigma_{l} = \id$, so that $\sigma_l=\sigma_{l'}$. Minimality of $\cE_H$ yields the claim. 

    Finally, let 
    \[ \cB := \bigsqcup_{l=1}^m \cB_l \times C_l \subseteq \cE_H.\]
    Then, $\cB$ is a full bisection of $\cE_H$, and $\Phi=\Ad_{\cB} \circ R_{\sigma}$, where $\sigma=\sigma_l$. 
\end{proof}

\subsection{The proof of Theorem~\ref{thm:A}}

Define 
\[ \sfM = \Homeo(\Zz_2)^H \rtimes \Bij(H) \subseteq \Homeo(X), \]
where $\Homeo(\Zz_2)^H$ acts on $X=\Zz_2^H$ in the canonical way, and $\Bij(H)$ acts on $X$ via permutation of coordinates. Concretely, 
\[ (((h_i)_i, \theta).x)_i = h_i(x_{\theta^{-1}i}),\quad (h_i)_i \in \Homeo(\Zz_2)^H, \theta \in \Bij(H). \]
Define 
\[ \sfC_H = \{ (h_i)_i \in \F^H \colon \mbox{there exists } f \in \F \mbox{ with } 
h_i = f \mbox{ for all but finitely many } i\}.\]

\begin{lemma} \label{lem:exact-bisection-intersection}
   \[ \F(\cG_H) \cap \sfM = \sfC_H \rtimes D_H.\] 
\end{lemma}
\begin{proof}
    Let $g=((h_i)_i,\theta) \in \F(\cG_H) \cap \sfM$, where $h_i \in \Homeo(\Zz_2)$ and $\theta \in \Bij(H)$. Since $g$ belongs to $\F(\cG_H)$, by Lemma~\ref{lem:bisection}, 
    we can choose a clopen partition $X = O_1 \sqcup \dots \sqcup O_m$ such that 
    \begin{equation} \label{eqn:exact}
        h_i(x_{\theta^{-1}i}) = s_{i,k}f_k(x_{{q_k^{-1}i}})+d_{i,k}
    \end{equation}
    for all $x \in O_k$, $i \in H$ and $k=1,\dots,m$, 
    where $s_{i,k} \in L_2$, $d_{i,k} \in \Zz[1/2]$, $f_k \in \F$, and $q_k \in D_H$. 
    We may further assume that $O_k$ is of the form 
    \[ O_k = \prod_{i \in S_k} C_{i,k} \times \prod_{i \not\in S_k} \Zz_2,\]
    where $C_{i,k} \subseteq \Zz_2$ is a coset, and $(d_{i,k},s_{i,k})=(0,1)$ for $i\not\in S_k$. We write $C_{i,k}=\Zz_2$ for $i \not\in S_k$. 

    Fix $k=1,\dots,m$ and put $q=q_k$. 
    We have $\theta^{-1}i=q^{-1}i$ for every $i \in H$. Indeed, if $\theta^{-1}i\neq q^{-1}i$ for some $i \in H$, by using two elements $x,x' \in O_k$ with $x_{\theta^{-1}i} \neq x'_{\theta^{-1}i}$ and $x_{q^{-1}i}= x'_{q^{-1}i}$, we can negate injectivity of $h_i$, which is a contradiction. Thus $\theta=q_k$ for all $k$ and we denote it by $q$. 
    For $i \not\in \bigcup_{k=1}^m S_k \cup qS_k$, we can see $h_i=f_k$ for all $k$ and denote it by $f$. Moreover, 
    we have $h_i \in \F$ for all $i \in H$. Indeed, by Equation~\eqref{eqn:exact}, we have 
    \[ h_i(x) = s_{i,k}f_k(x) + d_{i,k}\]
    for $x \in C_{q^{-1}i,k}$, and $\Zz_2 = C_{q^{-1}i,1} \cup \dots \cup C_{q^{-1}i,m}$ (note that they may not be disjoint). Therefore, $(h_i)_i \in \sfC_H$, so that $g \in \sfC_H \rtimes D_H$. 

    We prove the reverse inclusion. Let $g=((h_i)_i,q) \in \sfC_H \rtimes D_H$ with $h_i = f$ for $i \not\in S$, where $f \in \F$ and $S \subseteq H$ is a finite set. It is clear that $g \in \sfM$. For $i \in S$, let $\cB_i \subseteq \cK$ be the compact open full bisection whose unit map is $h_if^{-1}$. Then, the unit map of the full bisection 
    \[ \cB := \left( \prod_{i \in S} \cB_i \times \prod_{i\not\in S} \Zz_2 \right) \times \{(f,q)\}  \subseteq \cG_H\]
    is $g$. Therefore, $g \in \F(\cG_H)$. 
\end{proof}

\begin{proof}[Proof of Theorem~\ref{thm:main}]
    By Proposition~\ref{prop:injection}, the canonical map $\Aut(H) \to \Aut(\cG_H)$ induces the injective homomorphism $\Out(H) \to \Out(\cG_H)$. We show the surjectivity of this map. 
    
    Let $\Phi \in \Aut(\cG_H)$ and let $h=\Phi^{(0)}$. 
    By Proposition~\ref{prop:recovery-uptoinner} and Proposition~\ref{prop:cofinite-coordinate-recovery}, we may assume that $\Phi(\cE_H)=\cE_H$ and $h$ is of the form 
    \[ h(x,z) = (h_z(x), r_\kappa(z)) \qquad (x \in \Zz_2^A, z \in \Zz_2^{H\setminus A}), \]
    where $A,S \subseteq H$ are finite subsets with $|A|=|S|$, $\kappa \colon H \setminus S \to H\setminus A$ is a bijection, and $r_\kappa(z)_j = z_{\kappa(j)}$ for $z \in \Zz_2^{H\setminus A}$ and $j \in H \setminus S$. 

    By $|A|=|S|$, choose a bijection $\theta \colon H \to H$ which is an extension of $\kappa^{-1} \colon H \setminus A \to H \setminus S$. For $j \in H\setminus S$, we have 
    \[ (hR_{\theta^{-1}}^{(0)}x)_j = (R_{\theta^{-1}}^{(0)}x)_{\kappa(j)} = x_{\theta \kappa(j)}=x_j.\]
    Hence, by Proposition~\ref{prop:finite-coordinate}, we can choose $u \in \Inn(\cG_H)$ and $\sigma \in \Sym(S)$ such that $\Phi R_{\theta^{-1}} = u \circ R_\sigma$. Hence, $\Phi = uR_\rho$ with $\rho = \sigma \theta$. 

    We have $R_\rho \in \Aut(\cG_H)$ because $R_\rho = u^{-1}\Phi$. Fix $q \in D_H$. Then, since $\Inn(\cG_H)$ is a normal subgroup, we have $R_\rho R_q R_\rho^{-1} \in \Inn(\cG_H)$. Under the notation in Lemma~\ref{lem:exact-bisection-intersection}, $(R_\rho R_q R_\rho^{-1})^0 \in \sfM$ by definition. Therefore, 
    \[ R_{\rho q \rho^{-1}}^0 \in \F(\cG_H) \cap \sfM = \sfC_H \rtimes D_H\]
    by Lemma~\ref{lem:exact-bisection-intersection}. Since the homeomorphism-part of $R_{\rho q \rho^{-1}}$ is trivial, we have $\rho q \rho^{-1} \in D_H$. By the same argument, we also have $\rho^{-1}q\rho \in D_H$. Hence, $\rho \in N_{\Bij(H)}(D_H)$. 
    
    By Lemma~\ref{lem:normalizer-Q}, we can choose $q \in D_H$ and $\phi \in \Aut(H)$ with $\rho=q\phi$. Consequently, we have $\Phi = uR_{q}R_\phi$. Now the claim follows since $R_q$ is inner. 
\end{proof}

\begin{proof}[Proof of Theorem~\ref{thm:A}]
 Take $H$ as in Theorem~\ref{thm:group-realsiation}. Then, Theorem~\ref{thm:A} follows from Theorem~\ref{thm:main} combined with Proposition~\ref{prop:outer-groups} and Proposition~\ref{prop:GH}.
\end{proof}

\section{Further properties of the topological full groups}
In this section, we explain how to obtain the further properties of $\F(\cG_H)$ stated in the introduction.

\begin{proposition}
\label{prop:acyclic}
The topological full group $\F(\cG_H)$ is acyclic, i.e., $\H_n(\F(\cG_H))=\{0\}$ for every $n\geq 1$.
\end{proposition}
\begin{proof} 
Since $\cG_H$ is minimal, has comparison, and has Cantor unit space, \cite[Corollary 6.8]{Li25} implies that it suffices to show $\H_n(\cG_H)=0$ for every $n\geq 0$.

Recall that $\cG_2\subseteq\cK$ by Lemma~\ref{lem:G2-sub}. For each finite subset $S\subseteq H$, fix $i_S\in H\setminus S$, and let
\begin{equation*}
 \cR_S\coloneqq \{(g_i)_i\in \cE_H : g_i\in \cK\text{ for } i\in S, g_{i_S}\in\cG_2, g_i\in \Zz_2\text{ for } i\notin S\cup\{i_S\}\}.   
\end{equation*}
 Then, $\cE_H=\bigcup_S\mathcal R_S$, and $\cR_S\cong \cK^{|S|}\times \cG_2\times \Zz_2^\Nz$. Since $\H_n(\cG_2)=0$ for all $n\geq 0$, it follows from the K\"unneth formula \cite[Theorem~2.4]{Mat16} that $\H_n(\mathcal R_S)=0$ for all $n\geq0$, so that by continuity of homology (\cite[Proposition 4.7]{FKPS19}), we have $\H_n(\cE_H)=\varinjlim_S \H_n(\cR_S)=0$ for all $n\geq 0$.

Finally, Matui's Lyndon--Hochschild--Serre type spectral sequence
\cite[Theorem~3.8(2)]{Mat12},
\[
 \E^2_{p,q}=\H_p(\F\times D_H,\H_q(\mathcal \cE_H))
 \Longrightarrow \H_{p+q}(\cE_H\rtimes (\F\times D_H))
\]
has zero $E^2$-page. Since $\cG_H=\mathcal E_H\rtimes (\F\times D_H)$,
the result follows.
\end{proof}

\begin{corollary}
\label{cor:simple-fg}
    The group $\F(\cG_H)$ is simple and finitely generated.
\end{corollary}
\begin{proof}
 From the proof of Proposition~\ref{prop:acyclic}, we know that $\H_n(\cG_H)$ vanishes for all $n$. Hence, by \cite[Corollary 6.14]{Li25}, $\F(\cG_H)$ is perfect. 
Proposition~\ref{prop:GH} combined with \cite[Theorem~4.16]{Mat15} and \cite[Theorem~4.1]{Nek19} implies that the commutator subgroup $[\F(\cG_H),\F(\cG_H)]$ of $\F(\cG_H)$ is equal to the alternating group $\A(\cG_H)$ as defined in \cite{Nek19}. The group $\A(\cG_H)$ is simple by \cite[Theorem~1.1]{Nek19}.
Since $\cG_H$ is expansive by Proposition~\ref{prop:GH}, $\F(\cG_H)=\A(\cG_H)$ is finitely generated by \cite[Theorem~5.10]{Nek19}. 
\end{proof}

The following statement follows from the recent breakthroughs on non-hyperlinear, non-sofic, and non-MF groups \cite{F-FSS26}.
\begin{proposition}
\label{prop:non-sofic}
 The topological full group $\F(\cG_H)$ is neither
hyperlinear (in particular, it is not sofic) nor MF.  
\end{proposition}
\begin{proof}
For every integer $n\geq 1$, there is an embedding $nV\hookrightarrow \F(\cE_H)\leq \F(\cG_H)$.    
Indeed, we have $nV\cong \F(\cG_2^n)$ by \cite[Remark~5.13]{Mat16}. Let $S\subseteq H$ be a subset with $n$ elements, and put $Z\coloneqq \Zz_2^{H\setminus S}$. By Lemma~\ref{lem:G2-sub}, $\cG_2^S$ is an open subgroupoid of $\cK^S$ with the same unit space, so that there is a canonical embedding $nV \subseteq \F(\cK^S)$. Moreover, there is a canonical embedding $\F(\cK^S) \cong \F(\cK^S \times Z)$ by $\cB \mapsto \cB \times Z$ for $\cB \in \F(\cK^S)$. Finally, $\cK^S \times Z$ is an open subgroupoid of $\cG_H$ with the same unit space, so that $\F(\cK^S \times Z) \subseteq \F(\cG_H)$.  Thus, we get a canonical embedding $nV\hookrightarrow \F(\cE_H)$.

By \cite[Theorem~A.1]{F-FSS26}, this implies that $\F(\cE_H)$ (and hence $\F(\cG_H)$) is neither
hyperlinear (in particular it is not sofic) nor MF.   
\end{proof}

\section{Galois groups as outer automorphism groups of topological full groups}
\label{sec:ax+b}
In this section, we prove Theorem~\ref{thm:B}. Let $K$ be an algebraic number field with ring of algebraic integers $\cO_K$. The multiplicative monoid $\cO_K^\times\coloneqq\cO_K\setminus\{0\}$ acts on the additive group of $\cO_K$, giving an algebraic action $\cO_K^\times\acts\cO_K$ (see \cite[Example 7.11]{BruceLiI} and \cite[Section~5]{BruceLiII}). In the notation of Section~\ref{sec:AA}, we have $\sA=K$, $\sS=K^*$, and $\ol{A}=\ol{\cO_K}$, the profinite completion of $\cO_K$, which can be canonically identified with the ring of integral adeles of $K$. We let $\cH_K=(K\rtimes K^*)\ltimes\ol{\cO_K}$ denote the associated groupoid as in Definition~\ref{def:BruceLi-groupoid}.
We identify $\cO_K$ with its image in $\ol{\cO_K}$,
and recall that $K\cap \ol{\cO_K}=\cO_K$.

Every $\theta\in\Gal(K/\Qz)$ preserves $\cO_K$ and extends to a continuous
automorphism $\Phi_\theta^0$ of $\ol{\cO_K}$, and thus induces
$\Phi_\theta\in\Aut(\cH_K)$ by
\[
  \Phi_\theta(((b,a),x))
  =((\theta(b),\theta(a)),\Phi_\theta^0(x)).
\]
This gives a homomorphism
$\Gal(K/\Qz)\to\Aut(\cH_K)$.
For $\Phi\in\Aut(\cH_K)$, write
$\Phi^0\coloneqq\Phi\vert_{\ol{\cO_K}}$, and let $[\Phi]$ denote its image
in $\Out(\cH_K)$.

\begin{lemma}\label{lem:galois-inj}
The homomorphism
\[
  \Gal(K/\Qz)\longrightarrow\Out(\cH_K),
  \qquad \theta\longmapsto[\Phi_\theta],
\]
is injective.
\end{lemma}
\begin{proof}
Suppose that $\Phi_\theta$ is inner. Its unit map is then locally
given by affine maps from $K\rtimes K^*$. Hence, there are a nonzero
ideal $I$ of $\cO_K$ and $(b,a)\in K\rtimes K^*$ such that
\[
  \Phi_\theta^0(x)=b+ax\qquad(x\in\ol I).
\]
Taking $x=0$ gives $b=0$. Therefore, $\theta(x)=ax$ for all $x\in I$.
Since $x^2\in I$ whenever $x\in I$, multiplicativity gives
\[
  ax^2=\theta(x^2)=\theta(x)^2=a^2x^2.
\]
Choosing $x\ne0$ shows that $a=1$. Thus, $\theta$ fixes $I$
pointwise. Choose $n\in\Zz_{>0}$ such that $n\cO_K\subseteq I$.
For $y\in\cO_K$, we have $n\theta(y)=\theta(ny)=ny$, so
$\theta(y)=y$. Since $K$ is the fraction field of $\cO_K$, it follows
that $\theta=\id_K$.
\end{proof}

\begin{proof}[Proof of Theorem~\ref{thm:B}]
By Lemma~\ref{lem:galois-inj}, 
it remains to show the surjectivity of the map $\theta \mapsto [\Phi_\theta]$. Let $\Phi \in \Aut(\cH_K)$. Since $\Phi^0(\cO_K)=\cO_K$, which can be verified by computing isotropy in the same way as Lemma~\ref{lem:isotropy}, we may assume that  $\Phi^0(0)=0$ by adjusting $\Phi$ by inner automorphisms. 
Let $c\colon\cH_K\to K\rtimes K^*$ be the canonical cocycle
given by projecting onto the group coordinate. 

Theorem~\ref{thm:BruceLi-rigidity} gives us a nonzero ideal $I$ of $\cO_K$, and injective homomorphisms $\alpha\colon K^*\to K^*$ and $\beta\colon I\to K$ satisfying
\begin{equation}\label{eqn:equiv}
  \beta(ax)=\alpha(a)\beta(x)
  \qquad(a\in \cO_K^\times,\ x\in \cO_K)
\end{equation}
such that
\begin{equation}\label{eqn:xinI}
  c \circ \Phi(((x,1),0))=(\beta(x),1)
  \qquad(x\in I).
\end{equation}
We also use $\beta$ to denote the unique extension of $\beta$ to an injective homomorphism $K\hookrightarrow K$; then, the equivariance condition in \eqref{eqn:equiv} holds for all $a\in K^*$ and $x\in K$.
Taking sources and ranges in \eqref{eqn:xinI} gives
\[
  \Phi(((x,1),0))
    =((\beta(x),1),0)
  \qquad(x\in I),
\]
and hence
\begin{equation}\label{eqn:beta_c}
  \beta(x)=\Phi^0(x)
  \qquad(x\in I).
\end{equation}
Taking $x=1$ in \eqref{eqn:equiv}, we obtain
\[
  \alpha(a)=\beta(a)\beta(1)^{-1}
  \qquad(a\in K^*),
\]
where $\beta(1)\ne0$ by injectivity. Extend $\alpha$ to
$K$ by setting $\alpha(0)=0$. The displayed formula then holds
for all $a\in K$ and shows that this extension is additive.
It is multiplicative and unital because its restriction to $K^*$
is a group homomorphism. Thus, $\alpha$ is a field embedding
$K\to K$ fixing $\Qz$. Since $[K:\Qz]<\infty$, it is surjective,
and therefore $\alpha\in\Gal(K/\Qz)$.

By Equation~\eqref{eqn:beta_c}, we have 
\[ \alpha(x)k = \Phi^0(x) \qquad (x \in I), \]
where $k=\beta(1) \in K^*$. Therefore, 
\begin{equation} \label{eqn:galois}
   (\Phi \circ \Phi_\theta^{-1})^0(x) = kx \qquad (x \in \theta(I)), 
\end{equation}
where $\theta=\alpha$. 
By continuity, Equation~\eqref{eqn:galois} holds for $x \in \overline{\theta(I)}$, which is a clopen neighbourhood of $0$. 
Hence, $\Phi \circ \Phi_\theta^{-1}$ is inner by Lemma~\ref{lem:inner}.
\end{proof}


\begin{thebibliography}{99}

\bibitem{Arimoto} R. Arimoto, \emph{C*-selflessness of groups of homeomorphisms}, preprint, \href{https://arxiv.org/abs/2609.29399}{arXiv:2609.29399}.

\bibitem{BS19} K.A. Brix and E. Scarparo, \emph{C*-simplicity and representations of topological full groups of groupoids}, J. Funct. Anal. \textbf{277} (2019), no. 9, 2981--2996.


\bibitem{BKT} C. Bruce, Y. Kubota, and T. Takeishi, \emph{Groupoid homology and K-theory for algebraic actions from number theory}, J. Funct. Anal. \textbf{291} (2026), no. 9, Paper No. 111607, 90 pp. 

\bibitem{BruceLiI} C. Bruce and X. Li, \emph{Algebraic actions I. ${\rm C}^*$-algebras and groupoids}, J. Funct. Anal. \textbf{286} (2024), no. 4, Paper No. 110263, 57 pp.

\bibitem{BruceLiII} C. Bruce and X. Li, \emph{Algebraic actions II. Groupoid rigidity}, Compos. Math. \textbf{162} (2026), no. 5, 1213--1246.

\bibitem{BLT}  C. Bruce, X. Li, and T. Takeishi, \emph{Boundary actions of outer automorphism groups of Thompson-like groups}, preprint, \href{https://doi.org/10.48550/arXiv.2512.14324}{arXiv:2512.14324}.

\bibitem{CJ17} N.-P. Chung and Y. Jiang, \emph{Continuous cocycle superrigidity for
shifts and groups with one end}, Math. Ann. \textbf{368} (2017), nos.~3--4, 1109--1132.

\bibitem{Cohen20} D.B. Cohen, \emph{Continuous cocycle superrigidity for the full shift over a finitely generated torsion group}, Int. Math. Res. Not. IMRN \textbf{2020} (2020), no.~6, 1610--1620.

\bibitem{FKPS19} C. Farsi, A. Kumjian, D. Pask, A. Sims, \emph{Ample groupoids: equivalence, homology, and Matui's HK conjecture}, Münster J. Math. \textbf{12} (2019), no. 2, 411--451.

\bibitem{F-FSS26} F. Fournier-Facio, R. Sauer, and E. Schesler, \emph{Higher Brin--Thompson groups are Kazhdan}, preprint, \href{https://doi.org/10.48550/arXiv.2610.09524}{arXiv:2610.09524}

\bibitem{Fried} M. Fried, \emph{A note on automorphism groups of algebraic number fields}, Proc. Amer. Math. Soc. \textbf{80} (1980), no. 3, 386--388.

\bibitem{GPS99} T. Giordano, I.F. Putnam, and C.F. Skau, \emph{Full groups of Cantor minimal systems}, Israel J. Math. \textbf{111} (1999), 285--320.


\bibitem{GV26} R. Grigorchuk and Y. Vorobets, \emph{On maximal subgroups of ample groups}, Ergodic Theory Dynam. Systems \textbf{46} (2026), no. 11, 2726--2774.

\bibitem{Jiang23} Y. Jiang, \emph{Continuous orbit equivalence rigidity for left-right wreath product actions},
J. Funct. Anal. \textbf{285} (2023), no.~2, 109942. 

\bibitem{JM13} K. Juschenko and N. Monod, \emph{Cantor systems, piecewise translations and simple amenable groups}, Ann. of Math. (2) \textbf{178} (2013), no.~2, 775--787.


\bibitem{LBMB18} A. Le Boudec and N. Matte Bon, \emph{Subgroup dynamics and C*-simplicity of groups of homeomorphisms}, Ann. Sci. Éc. Norm. Supér. (4) \textbf{51} (2018), no. 3, 557--602.

\bibitem{Li25} X. Li, \emph{Ample groupoids, topological full groups, algebraic K-theory spectra and infinite loop spaces}. Forum Math. Pi. \textbf{13} (2025) e9., 1--56.

\bibitem{MBon14} N. Matte Bon, \emph{Subshifts with slow complexity and simple groups with the Liouville property}, Geom. Funct. Anal. \textbf{24} (2014), 1637--1659.

\bibitem{Mat06} H. Matui, \emph{Some remarks on topological full groups of Cantor minimal systems}, Internat. J. Math. \textbf{17} (2006), 231--251.


\bibitem{Mat12} H. Matui, \emph{Homology and topological full groups of \'{e}tale groupoids on totally disconnected spaces}, Proc. Lond. Math. Soc. (3) \textbf{104} (2012), no. 1, 27--56.

\bibitem{Mat15} H. Matui, \emph{Topological full groups of one-sided shifts of finite type}, J. Reine Angew. Math. \textbf{705} (2015), 35--84.

\bibitem{Mat16} H. Matui, \emph{\'{E}tale groupoids arising from products of shifts of finite type}, Adv. Math. \textbf{303} (2016), 502--548.

\bibitem{Min09} A. Minasyan, \emph{Groups with finitely many conjugacy classes and their automorphisms}, Comment. Math. Helv. \textbf{84} (2009), no. 2, 259--296.

\bibitem{Milhalik25} M. Mihalik, \emph{A Manual for Ends, Semistability and Simple Connectivity at Infinity for Groups and Spaces}, arXiv:2507.17060v2.

\bibitem{Nek04} V. Nekrashevych, \emph{Cuntz--Pimsner algebras of group actions}, J. Operator Theory \textbf{52} (2004), no.~2, 223--249.

\bibitem{Nek09} V. Nekrashevych, \emph{${\rm C}^*$-algebras and self-similar groups}, J. Reine Angew. Math. \textbf{630} (2009), 59--123.

\bibitem{Nek18} V. Nekrashevych, \emph{Palindromic subshifts and simple periodic groups of intermediate growth}, Ann. of Math. (2) \textbf{187} (2018), no.~3, 667--719.


\bibitem{Nek19} V. Nekrashevych, \emph{Simple groups of dynamical origin}, Ergodic Theory Dynam. Systems \textbf{39} (2019), no. 3, 707-732.

\bibitem{Neu76} P.M Neumann, \emph{The structure of finitary permutation groups}, Arch. Math. (Basel) \textbf{27} (1976), no. 1, 3--17.


\bibitem{Ob96} V. N. Obraztsov,
\emph{A new embedding scheme for groups and some applications},
J. Austral. Math. Soc. (Series A) \textbf{61} (1996), no.~2,
267--288. 

\bibitem{Rov99} C.E. R\"{o}ver, \emph{Constructing finitely presented simple groups that contain Grigorchuk groups}, J. Algebra \textbf{220} (1999), no.~1, 284--313.

\bibitem{SWZ19} R. Skipper, S. Witzel, and M.C.B. Zaremsky, \emph{Simple groups separated by finiteness properties}, Invent. Math. \textbf{215} (2019), 713--740.

\bibitem{Weibel} C.A. Weibel,
\emph{An introduction to homological algebra},
Cambridge Studies in Advanced Mathematics, vol.~38, Cambridge University Press, Cambridge, 1994.

\end{thebibliography}
\end{document}